\documentclass[a4paper,11pt]{amsart}

\usepackage{amsmath,amssymb,amsthm,mathtools}
\usepackage{booktabs}
\usepackage{xcolor,microtype}
\usepackage{geometry}
\usepackage{hyperref}
\hypersetup{colorlinks=true,linkcolor=blue,citecolor=blue,urlcolor=blue,
  pdftitle={Laplace Spectral Indices of Compact Helicoidal Minimal Surfaces in S3},
  pdfauthor={Shilin Li},
  pdfkeywords={helicoidal minimal surfaces, extremal metric, Lame equation, Floquet theory}}

\allowdisplaybreaks

\numberwithin{equation}{section}

\theoremstyle{plain}
\newtheorem{theorem}{Theorem}[section]
\newtheorem{proposition}[theorem]{Proposition}
\newtheorem{lemma}[theorem]{Lemma}
\newtheorem{corollary}[theorem]{Corollary}
\theoremstyle{definition}
\newtheorem{definition}[theorem]{Definition}
\theoremstyle{remark}

\newtheorem*{rotationalremark}{The rotational case}

\newcommand{\R}{\mathbb R}
\newcommand{\Z}{\mathbb Z}
\newcommand{\C}{\mathbb C}
\newcommand{\Q}{\mathbb Q}
\newcommand{\dd}{\,\mathrm d}
\newcommand{\ii}{\mathrm i}
\newcommand{\e}{\mathrm e}
\newcommand{\dist}{\operatorname{dist}}
\newcommand{\Area}{\operatorname{Area}}
\newcommand{\Spec}{\operatorname{Spec}}
\DeclareMathOperator{\lcm}{lcm}
\newcommand{\sn}{\operatorname{sn}}
\newcommand{\cn}{\operatorname{cn}}
\newcommand{\dn}{\operatorname{dn}}
\newcommand{\zminb}{z_{\min,\beta}}
\newcommand{\zmaxb}{z_{\max,\beta}}
\newcommand{\indone}{\mathbf 1}

\title[Laplace spectral indices of helicoidal minimal surfaces]
{Laplace Spectral Indices of Compact Helicoidal Minimal Surfaces in $\mathbb S^3$}
\author[S. L. Li]{Shilin Li}
\address{School of Mathematical Sciences, Laboratory of Mathematics and Complex Systems, Beijing Normal University, Beijing 100875, P. R. China.}
\email{lishilin@mail.bnu.edu.cn}


\begin{document}

\begin{abstract}
We study the Laplace spectrum of compact helicoidal minimal surfaces in
the unit $3$-sphere. For the compact members of positive pitch outside the Lawson boundary
family, we give finite formulas for the number of eigenvalues below $2$,
counted with multiplicity, and for the multiplicity of $2$ on the quotient
by the full period lattice of the immersion. In the nonflat case, character decomposition
and Fourier separation give weighted Sturm--Liouville problems with
quasiperiodic boundary conditions. At the threshold $2$, comparison
of quadratic forms reduces the count to a Lam\'e operator, whose
eigenvalues we count by Floquet theory. The spectral index is odd,
and the multiplicity of $2$ is even. The metric induced by the 
immersion is extremal for the normalized
eigenvalue functional whose index equals the number of eigenvalues
below $2$.
\end{abstract}

\maketitle

\section{Introduction}\label{sec:setting-results}

Spherical catenoids and Lawson's spherical helicoids are classical
families of minimal surfaces in the unit sphere $\mathbb S^3$.
The compact non-Clifford spherical catenoids are the immersed tori
obtained by Otsuki in his study of minimal hypersurfaces in spaces of
constant curvature \cite{Otsuki1970}. Lawson constructed an extensive
family of minimal surfaces in $\mathbb S^3$, including the spherical
helicoids that now bear his name \cite{Lawson1970}. 
Castro, Castro-Infantes,
and Castro-Infantes placed the spherical catenoids and Lawson spherical
helicoids in a common two-parameter family
$\operatorname{Hel}_c^h$ of helicoidal minimal immersions
\cite{Castro2024}. The parameter $h\ge0$ is the pitch, while
$0\le c<1/2$ determines the profile. The subfamilies $h=0$, $c>0$ and $c=0$, $h>0$ give the spherical
catenoids and the Lawson helicoids, respectively. The members with
$h=1$ parametrize the Clifford torus. 

We use the nonnegative Laplace--Beltrami operator
$\Delta_g=-\operatorname{div}_g\nabla$. For a closed connected
Riemannian surface $(M,g)$, write its eigenvalues, repeated according
to multiplicity, as
\[
 0=\mu_0(g)<\mu_1(g)\le\mu_2(g)\le\cdots,
 \qquad
 \mathcal N_M(\mu):=\#\{j\ge0:\mu_j(g)<\mu\}.
\]
For the minimal immersions considered below, we call $\mathcal N_M(2)$
the spectral index. The normalized eigenvalue functional
\[
 \Lambda_k(g):=\mu_k(g)\Area(g),\qquad k\ge1,
\]
is invariant under rescaling of the metric. Following
\cite[Definition~1]{PenskoiLawson2012}, a metric $g$ is extremal for
$\Lambda_k$ if every real-analytic family of metrics $g_t$ with
$g_0=g$ satisfies
\[
 \left.\frac{\mathrm d}{\mathrm d t}\Lambda_k(g_t)\right|_{t=0^+}
 \le0\le
 \left.\frac{\mathrm d}{\mathrm d t}\Lambda_k(g_t)\right|_{t=0^-}.
\]
At a multiple eigenvalue these one-sided derivatives need not agree.
The following consequence of the El Soufi--Ilias criterion
\cite[Theorem~3.1(ii)]{ElSoufiIlias2008} identifies the relevant index.
For the statement in terms of the eigenvalue counting function, see
also \cite[Proposition~2]{PenskoiLawson2012}.

\begin{corollary}
Let $X:(M^2,g)\to\mathbb S^3$ be an isometric minimal immersion of a
closed connected surface into the unit sphere. Then $g$ is extremal
for $\Lambda_{\mathcal N_M(2)}$.
\end{corollary}

\begin{proof}
By Takahashi's theorem \cite[Theorem~3]{Takahashi1966}, the coordinate
functions of $X=(X_1,\ldots,X_4)$ satisfy $\Delta_g X_i=2X_i$.
Thus $k=\mathcal N_M(2)$ is the first index with $\mu_k(g)=2$,
so $\mu_{k-1}(g)<\mu_k(g)$. Since $X$ is isometric,
$\sum_{i=1}^4 \mathrm{d}X_i\otimes\mathrm{d}X_i=g$.
The criterion applies at the first index of this eigenvalue cluster
under fixed-area deformations. Rescaling each metric to area $\Area(g)$
gives the assertion for $\Lambda_k$.
\end{proof}

Yau conjectured that for a closed embedded minimal surface in
$\mathbb S^3$, $2$ is the first positive eigenvalue. 
For background on this conjecture and estimates
for the first eigenvalue, see Brendle's survey
\cite[Section~5]{Brendle2013}. For a general minimal immersion,
positive eigenvalues may lie strictly below $2$.

Penskoi's work provides the closest spectral precedents. He computed
the extremal spectral indices of Otsuki tori
\cite{PenskoiOtsuki2013} and of Lawson tau-surfaces, including both
tori and Klein bottles, using the Lam\'e equation in the latter case
\cite{PenskoiLawson2012}. Moreover, every eigenfunction on an Otsuki
torus with eigenvalue below
$2$ is constant along the rotational orbits
\cite{PenskoiOtsuki2013}. Here we determine both the spectral index 
and the multiplicity of $2$
for the compact positive-pitch quotients with $0<c<1/2$.

For $0<c<1/2$ and $h\ge0$, the global helicoidal parametrization
of Ge--Li \cite[Eq.~(2.20)]{GeLi2026} is
\begin{equation}\label{eq:global-helicoidal-parametrization}
 X_c^h(s,t)
 =\left(
   \sqrt{1-z(s)^2}\,\e^{\ii(\lambda(s)+ht)},
   \ z(s)\e^{\ii t}
 \right)
 \in\mathbb S^3\subset\mathbb C^2,
\end{equation}
where $s$ is profile arclength, $t$ is the orbit parameter,
$z(s)$ is the profile height, and $\lambda(s)$ is a real-valued
lift of the profile longitude. 
Let $L$ be the least positive period of $z$, and let $q=q(h,c)$
denote the longitude increment, in turns, over one such
period. Integral formulas for $L$ and $q$ are given in
\eqref{eq:height-period} and \eqref{eq:longitude-increment},
respectively. Ge--Li proved that, for
$0<c<1/2$, the quotient is compact precisely when $h$ and $q$ are
rational, and that every automorphism of the parametrization is a
translation by a period vector
\cite[Theorem~3.11 and Corollary~4.1]{GeLi2026}. We write
\[
 \operatorname{Aut}(X_c^h)
 :=\{\Psi\in\operatorname{Diff}(\mathbb R^2):
       X_c^h\circ\Psi=X_c^h\},
 \qquad
 Q_c^h:=\mathbb R^2/\operatorname{Aut}(X_c^h).
\]
For the compact members under consideration, the period group is a
rank-two lattice, so $Q_c^h$ is a torus and the parametrization
descends to an immersion
$\overline X_c^h:Q_c^h\to\mathbb S^3$. We denote its induced metric
by $g_c^h$ and the lifted metric on the parameter plane by
$\widetilde g_c^h=(X_c^h)^*g_{\mathbb S^3}$. 

For $0<c<1/2$, $h>0$, and $h\ne1$, the helicoidal immersion is a
Lawson associate of a spherical catenoid \cite[Theorem~5.6]{Castro2024}.
Associated minimal immersions induce the same metric on their simply
connected covering surfaces \cite{Lawson1970}. To compute the spectrum
on the compact quotient, we must determine which separated solutions
satisfy the periods of the helicoidal immersion. The characters of a finite quotient of period lattices determine the
quasiperiodic boundary conditions for the separated equations.
At a fixed orbit frequency, several boundary phases may occur.
These phases are equally spaced on the circle, so their total
contribution can be determined by counting phase points on arcs.

For a compact nonflat member with $0<c<1/2$ and $h>0$, write the rational parameters in lowest
terms as
\[
 h=\frac j\nu,\qquad q=\frac pr,
 \qquad j,\nu,p,r\in\mathbb Z_{>0},
 \qquad \gcd(j,\nu)=\gcd(p,r)=1.
\]
Set
\begin{equation}\label{eq:period-D-R}
 D:=\frac{r}{\gcd(r,\nu)},
 \qquad R:=\sqrt{j^2+\nu^2}.
\end{equation}
$D$ is the least positive integer $d$ for which some $k\in\mathbb Z$
satisfies
\[
 X_c^h(s+dL,t+2\pi k)=X_c^h(s,t)
 \qquad\text{for all }(s,t)\in\mathbb R^2.
\]
The associated spherical catenoid is parametrized by
$\beta\in(0,\pi/2)$, determined by
\eqref{eq:beta-helicoidal-relation}; let $q_\beta$ be its longitude
increment, in turns, over one period of its height, as defined in
\eqref{eq:q-beta-profile-increment}. No rationality assumption on 
$q_\beta$ is needed.

We abbreviate $\mathcal N_{Q_c^h}(2)$ to $\mathcal N(2)$ and set
\[
 \operatorname{mult}_2(Q_c^h)
 :=\dim_{\mathbb R}\ker(\Delta_{g_c^h}-2).
\]
Our main result gives finite formulas for both quantities.

\begin{theorem}\label{thm:interior-main}
Let $Q_c^h$ be the quotient associated with a compact member satisfying
$0<c<1/2$, $h>0$, and $h\ne1$. Let $D,R$ be as in
\eqref{eq:period-D-R}, and let $q_\beta$ be the longitude increment
of the associated spherical catenoid. Then
\begin{gather*}
 \mathcal N(2)
 =G_0+2\sum_{1\le n<R}G_n,
 \qquad G_0=2\lceil Dq_\beta\rceil-1,\\
 \operatorname{mult}_2(Q_c^h)
 =H_0+2\sum_{1\le n\le R}H_n.
\end{gather*}
For each $n\in\Z$, consider the subspace of complex-valued functions
on $Q_c^h$ whose lifts to the $(s,t)$-plane have the form
$f(s)\exp(\ii nt/\nu)$.
For $|n|<R$, $G_n$ counts the eigenvalues below $2$ in this subspace,
with multiplicity. For $|n|\le R$, $H_n$ is the complex dimension of
its eigenspace at $2$. Explicit formulas for $G_n$ and $H_n$ are given
in \eqref{eq:G-n-definition} and \eqref{eq:H-n-definition},
respectively. The expression for $G_0$ follows from
Corollary~\ref{cor:zero-layer-parity}. In particular,
$\mathcal N(2)$ is odd and $\operatorname{mult}_2(Q_c^h)$ is even.
\end{theorem}

On the Clifford line $h=1$, fix $0<c<1/2$. Up to an ambient isometry,
the image of $\overline X_c^1$ is the standard Clifford torus
\cite[Remark~5.8]{Castro2024}. Since $q(1,c)=1$ by
\cite[Eq.~(3.19)]{GeLi2026}, the compactness criterion gives that
$Q_c^1$ is compact. The induced immersion onto the Clifford torus is
therefore a finite covering, since it is a local isometry.
Both $h$ and $q$ equal $1$, so Ge--Li's quotient area formula gives
$\Area(Q_c^1)=E(1,c)=2\pi^2$
\cite[Eqs.~(5.13)--(5.14)]{GeLi2026}, where $E(1,c)$ is the area of
one parameter rectangle. This equals the area of the Clifford torus,
so the covering has degree one. In the angular
coordinates $u,v$ of its two circle factors, each of period $2\pi$,
the metric is $\tfrac12(\dd u^2+\dd v^2)$. The Fourier modes 
$\exp(\ii(k_1u+k_2v))$, $(k_1,k_2)\in\Z^2$,
have eigenvalues $2(k_1^2+k_2^2)$. Only the constant mode lies below $2$, 
and the four pairs $(\pm1,0),(0,\pm1)$ give
\[
 \mathcal N_{Q_c^1}(2)=1,\qquad \operatorname{mult}_2(Q_c^1)=4.
\]
Together with Theorem~\ref{thm:interior-main}, this proves that the
index is odd and the multiplicity of $2$ is even for every compact
member with $0<c<1/2$ and $h>0$.

For the nonflat case, Section~\ref{sec:geometric-reduction} derives
global conformal coordinates and the common conformal factor on the covering plane.
Section~\ref{sec:quotient-lattice} identifies the full period lattice
and derives the character and Fourier decompositions.
Section~\ref{sec:single-mode-analysis} uses the Lam\'e equation and
Floquet theory to count the eigenvalues below $2$ in each separated
problem and to determine when $2$ is an eigenvalue.
Section~\ref{sec:global-counting} groups the components with the same
frequency and proves the global formulas for the spectral index and
the multiplicity of $2$.

\section{Geometric setup and conformal reduction}\label{sec:geometric-reduction}

Throughout this section, we assume $0<c<1/2$ and $h\ge0$ and write
$g=\widetilde g_c^h$ for the induced metric on the parameter plane.

\subsection{The helicoidal immersion and its induced metric}

In the coordinates of \eqref{eq:global-helicoidal-parametrization},
the spherical angular momentum $\mathcal K_c^h$ of the profile is
given by \cite[Eq.~(3.4)]{Castro2024}
\begin{equation}\label{eq:angular-momentum-longitude}
 \mathcal K_c^h(z(s))=-(1-z(s)^2)(\partial_s\lambda)(s).
\end{equation}
Set
\[
 a_h:=\sqrt{1+h^2},\qquad
 F_c^h(z):=1-z^2-\bigl(\mathcal K_c^h(z)\bigr)^2.
\]
The height reconstruction equation is $(\partial_s z)^2=F_c^h(z)$.
By the global reconstruction of Ge--Li
\cite[Lemma~2.1 and the construction in Eqs.~(2.10)--(2.14)]{GeLi2026}, $z$ is smooth,
positive, nonconstant, and periodic. Its minimum and maximum are
\begin{equation}\label{eq:helicoidal-height-extrema}
 z_{\min}:=\sqrt{\frac{1-\delta}{2}},\qquad
 z_{\max}:=\sqrt{\frac{1+\delta}{2}},\qquad
 \delta:=\sqrt{1-4c^2}.
\end{equation}
By \cite[Eq.~(2.10)]{GeLi2026}, the half-period $\ell$
and the period $L$ are given by
\begin{equation}\label{eq:height-period}
 \ell=\int_{z_{\min}}^{z_{\max}}\frac{\dd u}{\sqrt{F_c^h(u)}},
 \qquad L=2\ell.
\end{equation}
The height satisfies
\begin{equation}\label{eq:z-global-ode}
 (\partial_s z)^2=F_c^h(z(s))
 =\frac{z(s)^2(z(s)^2-z_{\min}^2)(z_{\max}^2-z(s)^2)}
 {z(s)^4+h^2c^2},
 \qquad z_{\min}\le z(s)\le z_{\max}.
\end{equation}
The least positive period of $z$ is $L$ by \cite[Lemma~3.2]{GeLi2026}.
We normalize the profile so that $z(0)=z_{\min}$, $\lambda(0)=0$,
and $z$ is increasing on $(0,\ell)$, as in \cite[Eqs.~(2.11) and~(2.16)]{GeLi2026}.
The explicit expressions for $\mathcal K_c^h$ and the coefficients
of the induced metric are given by \cite[Corollary~5.1 and
Eq.~(4.1)]{Castro2024}
\begin{equation}\label{eq:angular-momentum-and-original-metric}
\begin{gathered}
 g=g_{11}\dd s^2+2g_{12}\dd s\dd t+g_{22}\dd t^2,\\
 \mathcal K_c^h(z)
 =-\frac{c\sqrt{h^2+(1-h^2)z^2}}{\sqrt{z^4+h^2c^2}},\\
 g_{11}=1,\qquad
 g_{12}(s)=-h\mathcal K_c^h(z(s)),\qquad
 g_{22}(s)=h^2+(1-h^2)z(s)^2.
\end{gathered}
\end{equation}
In particular,
\begin{equation}\label{eq:longitude-derivative}
 (\partial_s \lambda)(s)
 =\frac{c\sqrt{g_{22}(s)}}{(1-z(s)^2)\sqrt{z(s)^4+h^2c^2}}>0.
\end{equation}

\subsection{Global conformal coordinates}

To separate variables in the spectral problem, we seek conformal
coordinates in which the metric depends on only one variable. The
coordinate change must be global, and its increments over one height
period are needed to express the quotient lattice in these coordinates.
Completing the square in the helicoidal metric gives
\[
 g=\frac{\det g}{g_{22}}\dd s^2
   +g_{22}\left(\dd t+\frac{g_{12}}{g_{22}}\dd s\right)^2.
\]
The normalization $a_h=\sqrt{1+h^2}$ makes the sum of the extremal
values of the squared conformal factor equal to $1$.

\begin{proposition}
\label{prop:common-conformal-coordinates}
Assume $0<c<1/2$ and $h\ge0$. Define
\begin{align}
 x(s)
 &:=\int_0^s
 \frac{a_h z(u)^2}{\sqrt{g_{22}(u)}\sqrt{z(u)^4+h^2c^2}}\dd u,
 \label{eq:x-direct-definition}\\
 Y(s)
 &:=\int_0^s
 \frac{-a_h h\mathcal K_c^h(z(u))}{g_{22}(u)}\dd u,
 \label{eq:Y-direct-definition}\\
 y(s,t)&:=a_h t+Y(s).\notag
\end{align}
Then $(s,t)\mapsto(x,y)$ is an orientation-preserving global diffeomorphism and
\begin{equation}\label{eq:metric-direct-conformalization}
 g=\rho(x)^2(\dd x^2+\dd y^2),
 \qquad
 \rho(x(s))^2=\frac{g_{22}(s)}{1+h^2}.
\end{equation}
Under the height-period shift $(s,t)\mapsto(s+L,t)$, the $x$- and $y$-displacements
\begin{equation}\label{eq:common-coordinate-periods-derived}
 P:=x(s+L)-x(s),\qquad
 d_y:=y(s+L,t)-y(s,t)
\end{equation}
are independent of $(s,t)$ and are given by
\begin{equation}\label{eq:coordinate-increment-integrals}
 \begin{aligned}
 P&=\int_0^L
 \frac{a_h z(u)^2}{\sqrt{g_{22}(u)}\sqrt{z(u)^4+h^2c^2}}\dd u,\\
 d_y&=\int_0^L
 \frac{-a_h h\mathcal K_c^h(z(u))}{g_{22}(u)}\dd u.
 \end{aligned}
\end{equation}
\end{proposition}

\begin{proof}
From \eqref{eq:angular-momentum-and-original-metric},
\[
 \det g
 =g_{22}(s)-h^2\bigl(\mathcal K_c^h(z(s))\bigr)^2
 =\frac{z(s)^4g_{22}(s)}{z(s)^4+h^2c^2},
\]
and hence
\[
 (\partial_s x)(s)=\frac{a_h z(s)^2}{\sqrt{g_{22}(s)}\sqrt{z(s)^4+h^2c^2}}
      =\frac{a_h\sqrt{\det g}}{g_{22}(s)}>0.
\]
Also $\partial_s Y=a_hg_{12}/g_{22}$. Substitution in the completed-square
expression gives \eqref{eq:metric-direct-conformalization}.
Since $\partial_s x$ is positive, continuous, and $L$-periodic, it has a positive
lower bound on $\R$. Thus $x(s)\to\pm\infty$ as $s\to\pm\infty$, and
$x:\R\to\R$ is an orientation-preserving global diffeomorphism.
The second coordinate is recovered by $t=(y-Y(s))/a_h$,
so the full coordinate change is also a global diffeomorphism. Since $y(s,t)=a_ht+Y(s)$, its increment at fixed $t$ equals
$Y(s+L)-Y(s)$. Integrating the $L$-periodic derivatives
$\partial_s x$ and $\partial_s Y$ over one period gives
\eqref{eq:coordinate-increment-integrals}.
\end{proof}

\subsection{The conformal factor and its least period}

When $h=1$, Proposition~\ref{prop:common-conformal-coordinates}
gives $\rho^2\equiv 1/2$. For the remainder of this subsection, assume
$h\ne1$.
The associated spherical catenoid is $X_{\frac12\sin\beta}^{0}$ with $0<\beta<\pi/2$,
whose parameter $\tfrac12\sin\beta$ generally differs from $c$
\cite[Definition~3.6 and Theorem~5.2]{Castro2024}. The relation between
$\beta$ and the helicoidal parameters is
\cite[Theorem~5.6, Eq.~(5.8)]{Castro2024}:
\begin{equation}\label{eq:beta-helicoidal-relation}
 \cos\beta=\frac{|1-h^2|}{1+h^2}\sqrt{1-4c^2}.
\end{equation}
The height formula \cite[Eq.~(3.13)]{Castro2024} gives the minimum
and maximum heights of this catenoid:
\[
 \zminb:=\sqrt{\frac{1-\cos\beta}{2}}=\sin\frac\beta2,
 \qquad
 \zmaxb:=\sqrt{\frac{1+\cos\beta}{2}}=\cos\frac\beta2.
\]
Both extrema depend only on $\beta$, and $\zminb^2+\zmaxb^2=1$.
Within a fixed associated family, $(h,c)$ vary subject to
\eqref{eq:beta-helicoidal-relation} with $\beta$ held constant.

By \eqref{eq:metric-direct-conformalization},
\eqref{eq:helicoidal-height-extrema}, and \eqref{eq:beta-helicoidal-relation},
the minimum and maximum of $\rho$ are $\zminb$ and $\zmaxb$, respectively.
More precisely,
\begin{equation}\label{eq:two-height-extrema}
 (\zminb^2,\zmaxb^2)=\frac1{1+h^2}
 \begin{cases}
 \bigl(h^2+(1-h^2)z_{\min}^2,\ h^2+(1-h^2)z_{\max}^2\bigr),&0\le h<1,\\
 \bigl(h^2+(1-h^2)z_{\max}^2,\ h^2+(1-h^2)z_{\min}^2\bigr),&h>1.
 \end{cases}
\end{equation}
For $0<m<1$, the incomplete elliptic integral of the first kind is
\[
 \mathbf F(\theta\mid m):=\int_0^\theta
 \frac{\dd t}{\sqrt{1-m\sin^2t}}.
\]
The complete elliptic integral of the first kind is defined by
\[
 K(k):=\int_0^{\pi/2}\frac{\dd t}{\sqrt{1-k^2\sin^2t}},\qquad 0<k<1.
\]
The Jacobi amplitude $\operatorname{am}(\tau\mid m)$ is the inverse of
$\theta\mapsto \mathbf F(\theta\mid m)$ on $\R$. The Jacobi elliptic functions are
\[
 \sn(\tau\mid m)=\sin\operatorname{am}(\tau\mid m),\quad
 \cn(\tau\mid m)=\cos\operatorname{am}(\tau\mid m),\quad
 \dn(\tau\mid m)=\sqrt{1-m\sn^2(\tau\mid m)}.
\]
The Jacobi functions use the parameter $m$, whose modulus is $\sqrt m$;
thus $\mathbf F(\pi/2\mid m)=K(\sqrt m)$.
We use
\begin{equation}\label{eq:jacobi-identities}
 \begin{gathered}
 \sn^2+\cn^2=1,\qquad \dn^2+m\sn^2=1,\\
 \partial_\tau\sn=\cn\dn,\qquad
 \partial_\tau\cn=-\sn\dn,\qquad
 \partial_\tau\dn=-m\sn\cn.
 \end{gathered}
\end{equation}
Under $\tau\mapsto\tau+2K(\sqrt m)$, $\sn$ and $\cn$ change sign, while
$\dn$ is unchanged; $\dn^2$ has least positive period $2K(\sqrt m)$.
See \cite{Arscott1964} for these identities and periodicity properties.

The conformal coordinates reduce the metric to a single function
$\rho$. To identify the separated equation and the interval for the
spectral analysis, we now determine $\rho$ explicitly and compute its
least positive period.

\begin{proposition}\label{prop:common-conformal-factor}
Assume $0<c<1/2$, $h\ge0$, and $h\ne1$. Let
$\beta$ be determined by \eqref{eq:beta-helicoidal-relation}, and set
\[
 m:=\frac{\zmaxb^2-\zminb^2}{\zmaxb^2}
 =\frac{2\cos\beta}{1+\cos\beta}\in(0,1).
\]
After translating the respective conformal coordinates so that the
maxima occur at the origin, the helicoidal and associated catenoid
metrics have the common conformal factor
\begin{equation}\label{eq:rho-dn}
 \rho(x)^2=\zmaxb^2\dn^2\!\left(\zmaxb x\mid m\right).
\end{equation}
Its least positive period is
\begin{equation}\label{eq:P-period}
 P=\frac{2K(\sqrt m)}{\zmaxb},
\end{equation}
and
\begin{equation}\label{eq:key-normalization}
 2-m=\frac1{\zmaxb^2}.
\end{equation}
\end{proposition}

\begin{proof}
Set
\[
 v(x):=\rho(x)^2,
 \qquad
 A:=\frac{1-h^2}{1+h^2}.
\]
By \eqref{eq:metric-direct-conformalization},
\begin{equation}\label{eq:centered-conformal-factor}
 v(x(s))-\frac12=A\left(z(s)^2-\frac12\right).
\end{equation}
By \eqref{eq:two-height-extrema}, the minimum and maximum of $v$ are
$\zminb^2$ and $\zmaxb^2$. Moreover,
\[
 (v-\zminb^2)(\zmaxb^2-v)
 =A^2(z^2-z_{\min}^2)(z_{\max}^2-z^2).
\]
Differentiating \eqref{eq:centered-conformal-factor} gives
\[
 (\partial_xv)(x(s))
 =\frac{2Az(s)(\partial_s z)(s)}{(\partial_s x)(s)}.
\]
By \eqref{eq:x-direct-definition} and \eqref{eq:z-global-ode},
\[
 \frac{z^2(\partial_s z)^2}{(\partial_s x)^2}
 =\frac{g_{22}}{a_h^2}(z^2-z_{\min}^2)(z_{\max}^2-z^2).
\]
Substituting $g_{22}/a_h^2=v$ gives
\begin{equation}\label{eq:rho-direct-elliptic-ode}
 (\partial_xv)^2
 =4A^2v(z^2-z_{\min}^2)(z_{\max}^2-z^2)
 =4v(v-\zminb^2)(\zmaxb^2-v).
\end{equation}
The critical points of $v$ are isolated by Ge--Li's reconstruction.
Differentiating \eqref{eq:rho-direct-elliptic-ode} where $\partial_xv\ne0$
and extending by continuity gives a second-order equation valid on $\R$.
After translating the coordinate so that $v$ attains its maximum at $x=0$,
we obtain the initial-value problem
\begin{equation}\label{eq:v-second-order-ivp}
 \partial_x^2v=-6v^2+4v-2\zminb^2\zmaxb^2,
 \qquad v(0)=\zmaxb^2,\qquad (\partial_xv)(0)=0.
\end{equation}
To identify the solution, set
\[
 v_*(x):=\zmaxb^2\dn^2(\zmaxb x\mid m).
\]
The identities \eqref{eq:jacobi-identities} give
\[
 \begin{aligned}
 \partial_xv_*
 &=-2m\zmaxb^3\sn(\zmaxb x\mid m)
   \cn(\zmaxb x\mid m)\dn(\zmaxb x\mid m),\\
 \partial_x^2v_*
 &=-6v_*^2+4(2-m)\zmaxb^2v_*-2(1-m)\zmaxb^4.
 \end{aligned}
\]
By the definition of $m$ and $\zminb^2+\zmaxb^2=1$,
\[
 (1-m)\zmaxb^2=\zminb^2,\qquad
 (2-m)\zmaxb^2=1.
\]
Consequently,
\[
 \partial_x^2v_*=-6v_*^2+4v_*-2\zminb^2\zmaxb^2,
 \qquad v_*(0)=\zmaxb^2,\qquad (\partial_xv_*)(0)=0.
\]
Thus $v_*$ satisfies \eqref{eq:v-second-order-ivp}. Uniqueness for this
initial-value problem gives $v=v_*$, proving \eqref{eq:rho-dn}; the second
identity above is \eqref{eq:key-normalization}.

Formula~\eqref{eq:rho-dn} depends only on $\beta$ and applies also to
the associated catenoid, for which $h=0$ and $c=\tfrac12\sin\beta$.

By \eqref{eq:common-coordinate-periods-derived}, $P$ is a period of $v$.
The height $z$ has exactly one minimum and one maximum per height
period \cite[Section~2.2, following Eq.~(2.14)]{GeLi2026}. Since $x$ is strictly increasing
and $v(x(s))$ is affine in $z(s)^2$ with nonzero slope, successive
maxima of $v$ are separated by $P$. Any period carries a maximum to
a maximum, so $P$ is the least positive period.
Since $\dn^2(\cdot\mid m)$ has least positive period $2K(\sqrt m)$,
the explicit expression for $v$ gives \eqref{eq:P-period}.
\end{proof}

Henceforth, replace $x(s)$ by $x(s)-x(s_*)$, where $s_*=\ell$ for
$0\le h<1$ and $s_*=0$ for $h>1$. Then $\rho$ attains its maximum
at $x=0$. This translation preserves the increments $P$ and $d_y$.

\section{Period lattice and spectral decomposition}\label{sec:quotient-lattice}

For $0<c<1/2$ and $h\ge0$, the normalized longitude
increment is defined, independently of compactness, by
\cite[Definition~3.3]{GeLi2026}
\begin{equation}\label{eq:longitude-increment}
 q(h,c)
 :=\frac{\lambda(s+L)-\lambda(s)}{2\pi}
 =\frac{1}{2\pi}\int_s^{s+L}\partial_u\lambda(u)\dd u.
\end{equation}
Here $L$ is the least positive height period. By
\eqref{eq:longitude-derivative}, $\partial_s\lambda$ depends only on the
$L$-periodic height $z$, so the increment is independent of $s$.
We use the following global results of Ge--Li
\cite[Theorem~3.11 and Corollary~4.1]{GeLi2026}.

\begin{proposition}\label{prop:ge-li-global-data}
Assume $0<c<1/2$ and $h\ge0$, and let $q=q(h,c)$.
\begin{enumerate}
\item The member $\operatorname{Hel}_c^h$ is compact if and only if
$h,q\in\Q$.
\item Its period group in the $(s,t)$-plane is
\[
 \operatorname{Per}(X_c^h)
 =\{(m_1L,2\pi m_2):m_1,m_2\in\Z,\ m_1q+m_2h\in\Z\}.
\]
The automorphisms of $X_c^h$ are precisely the translations by
vectors in $\operatorname{Per}(X_c^h)$.
\end{enumerate}
\end{proposition}

For the remainder of this section, assume $h,q\in\Q$.
By Proposition~\ref{prop:common-conformal-coordinates}, the coordinate change
\begin{equation}\label{eq:common-coordinate-change}
 x=x(s),\qquad y=a_ht+Y(s)
\end{equation}
has increments $P,d_y$ over one height period, including when $h=1$.
The parameter shifts $(s,t)\mapsto(s+L,t)$ and $(s,t)\mapsto(s,t+2\pi)$
become translations by $\gamma_1$ and $\gamma_2$, respectively, where
\[
 \gamma_1:=(P,d_y),\qquad
 \gamma_2:=(0,2\pi a_h),\qquad
 \Gamma_0:=\Z\gamma_1\oplus\Z\gamma_2.
\]
Both generators preserve the lifted metric. More generally, the translation
\[
 (s,t)\longmapsto(s+m_1L,t+2\pi m_2),\qquad m_1,m_2\in\Z,
\]
becomes
\begin{equation}\label{eq:lattice-translation-correspondence}
 (x,y)\longmapsto(x+m_1P,\ y+m_1d_y+2\pi a_h m_2).
\end{equation}
The period condition in Proposition~\ref{prop:ge-li-global-data}
therefore gives the full immersion lattice in conformal coordinates,
\begin{equation}\label{eq:xy-full-period-lattice}
 \Gamma_X:=\left\{m_1\gamma_1+m_2\gamma_2:m_1,m_2\in\Z,\ m_1q+m_2h\in\Z\right\}.
\end{equation}
The lattices $\Gamma_0$ and $\Gamma_X$ are the conformal-coordinate
representatives of $\Lambda_{\rm par}$ and $\Lambda_X$ in
\cite[Eq.~(4.4)]{GeLi2026}. In particular,
\[
 Q_c^h\cong\R^2/\Gamma_X.
\]
The quotient metric $g_c^h$ has lift
$\widetilde g_c^h=\rho(x)^2(\dd x^2+\dd y^2)$.

For $h>0$, use the reduced representation $h=j/\nu$ introduced
in the Introduction; for the rotational case $h=0$, set $j=0$ and
$\nu=1$. Write $q=p/r$ in lowest terms and set
\begin{equation}\label{eq:rational-data}
 p,r\in\Z_{>0},\qquad \gcd(p,r)=1,
 \qquad N:=\lcm(\nu,r).
\end{equation}
With the same definitions $D=r/\gcd(r,\nu)$ and $R=\sqrt{j^2+\nu^2}$
as in \eqref{eq:period-D-R}, we have $N=\nu D$ also when $h=0$.

For an integer $d$, Proposition~\ref{prop:ge-li-global-data} gives the
following criterion for a period with first component $dL$:
\[
 \exists\,k\in\Z:\ dq+kh\in\Z
 \quad\Longleftrightarrow\quad \nu d q\in\Z
 \quad\Longleftrightarrow\quad r\mid \nu d
 \quad\Longleftrightarrow\quad D\mid d.
\]
The first equivalence uses $\gcd(j,\nu)=1$, and the second uses
$\gcd(p,r)=1$. Thus $D$ is the least positive such $d$.

We identify functions on $Q_c^h$ with their $\Gamma_X$-periodic lifts
to $\R^2$ and work over $\C$; complexification preserves the multiplicity
of each real Laplace eigenvalue. The lifted metric is $\Gamma_0$-periodic,
but functions on $Q_c^h$ need only be $\Gamma_X$-periodic. The next
proposition shows that the deck transformation group
$\Gamma_0/\Gamma_X$ is finite cyclic. We use its irreducible complex
characters to decompose the function space over a fundamental domain
of $\Gamma_0$.

\begin{proposition}\label{prop:character-decomposition}
One has
\[
 \Gamma_X\subset\Gamma_0,
 \qquad [\Gamma_0:\Gamma_X]=N,
\]
and the deck group of the finite covering
\[
 \R^2/\Gamma_X\longrightarrow\R^2/\Gamma_0
\]
is the cyclic group $\Gamma_0/\Gamma_X$ of order $N$. Its irreducible complex
characters are indexed by
$a=0,\dots,N-1$ and are given by
\begin{equation}\label{eq:finite-character-definition}
 \widehat\chi_a\left([m_1\gamma_1+m_2\gamma_2]\right)
 :=\exp\left(2\pi\ii a(m_1q+m_2h)\right).
\end{equation}
Consequently,
\begin{equation}\label{eq:L2-character-decomposition}
 L^2(Q_c^h;\C)=\bigoplus_{a=0}^{N-1}\mathcal H_a,
\end{equation}
where $\mathcal H_a$ consists of functions $f_a$ satisfying, almost everywhere,
\begin{align}
 f_a(x+P,y+d_y)&=\e^{2\pi\ii a q}f_a(x,y),
 \label{eq:character-gamma1}\\
 f_a(x,y+2\pi a_h)&=\e^{2\pi\ii a h}f_a(x,y).
 \label{eq:character-gamma2}
\end{align}
The character projections commute with $\Delta_{g_c^h}$, so each
Laplace eigenspace decomposes into its character components.
\end{proposition}

\begin{proof}
The translation correspondence \eqref{eq:lattice-translation-correspondence}
identifies Ge--Li's period subgroup with $\Gamma_X\subset\Gamma_0$.
Their index formula \cite[Lemma~4.2]{GeLi2026} therefore gives
\[
 [\Gamma_0:\Gamma_X]=\operatorname{lcm}(r,\nu)=N.
\]
Under the identification
$\Z^2\cong\Gamma_0$, $(m_1,m_2)\mapsto m_1\gamma_1+m_2\gamma_2$,
the homomorphism
\[
 \chi:\Z^2\longrightarrow\R/\Z,
 \qquad \chi(m_1,m_2)=m_1q+m_2h\pmod\Z
\]
has kernel corresponding to $\Gamma_X$ by \eqref{eq:xy-full-period-lattice}.
Hence
\[
 \Gamma_0/\Gamma_X\cong\Z^2/\ker\chi\cong\operatorname{im}\chi
\]
is a finite subgroup of $\R/\Z$ of order $N$, and is therefore cyclic.
In a complex representation, a generator of this group acts by a matrix
whose $N$th power is the identity. Each eigenline is invariant under
the group, so irreducibility forces dimension one. The generator can
act by any $N$th root of unity, giving the $N$ characters $\widehat\chi_a$
in \eqref{eq:finite-character-definition}.

For $\gamma\in\Gamma_0$, translation induces the isometry
$T_\gamma([(x,y)])=[(x,y)+\gamma]$ of $Q_c^h$.
Since $T_{\gamma+\lambda}=T_\gamma$ for $\lambda\in\Gamma_X$, the
pullback $U_{[\gamma]}f:=f\circ T_\gamma$ is well defined. It is
unitary: $T_\gamma$ preserves the area measure and $U_{[-\gamma]}$
is its inverse.
With $\widehat\chi_a$ as defined in \eqref{eq:finite-character-definition},
the orthogonal projection of $f$ onto the character space $\mathcal H_a$ is
\[
 f_a:=\frac1N\sum_{[\gamma]\in\Gamma_0/\Gamma_X}
 \overline{\widehat\chi_a([\gamma])}\,U_{[\gamma]}f.
\]
For $b\in\Gamma_0/\Gamma_X$, reindexing the sum by $g=[\gamma]+b$ gives
\[
 U_b f_a
 =\frac1N\sum_{g\in\Gamma_0/\Gamma_X}
   \overline{\widehat\chi_a(g-b)}\,U_g f
 =\widehat\chi_a(b)f_a.
\]
Taking $b=[\gamma_1],[\gamma_2]$ yields
\eqref{eq:character-gamma1}--\eqref{eq:character-gamma2}.
Character orthogonality gives the direct sum \eqref{eq:L2-character-decomposition}.
Since these translations are isometries, the action commutes with the
Laplacian and every character space is invariant.
\end{proof}

By the conformal expression for $\widetilde g_c^h$, in the conformal
coordinates $(x,y)$ on the covering plane $\R^2$, the lifted nonnegative
Laplace--Beltrami operator is
\begin{equation}\label{eq:conformal-laplacian}
 \Delta_{\widetilde g_c^h}
 =\rho^{-2}(-\partial_x^2-\partial_y^2).
\end{equation}

Each character component $f_a$ admits a Fourier expansion in $y$.
The Laplacian preserves each Fourier mode subspace because $\rho$ depends
only on $x$. The oblique shift determines the corresponding quasiperiodic
boundary condition in $x$.

\begin{proposition}\label{prop:mode-separation}
For $0\le a<N$ and $k\in\Z$, define the Fourier frequency
\begin{equation}\label{eq:eta-alpha}
 \eta_{a,k}:=\frac{k+ah}{a_h}
\end{equation}
and the quasiperiodic boundary phase in the $x$-direction
\begin{equation}\label{eq:alpha-definition}
 \alpha_{a,k}\equiv2\pi aq-\eta_{a,k}d_y\pmod{2\pi}.
\end{equation}
For each pair $(a,k)$, write $\eta=\eta_{a,k}$ and $\alpha=\alpha_{a,k}$.
The subspace of $\mathcal H_a$ consisting of functions of the form
$\e^{\ii\eta y}w(x)$ is called the $(a,k)$ Fourier mode subspace.
The function $f_{a,k}(x,y):=\e^{\ii\eta y}w(x)$ belongs to $\mathcal H_a$
and is a Laplace eigenfunction on $Q_c^h$ with eigenvalue $\mu$ precisely when
$w\not\equiv0$ solves
\begin{equation}\label{eq:weighted-SL}
 -\partial_x^2w+\eta^2w=\mu\rho^2w
\end{equation}
with boundary conditions
\begin{equation}\label{eq:quasiperiodic-bc}
 w(x+P)=\e^{\ii\alpha}w(x),\qquad
 (\partial_xw)(x+P)=\e^{\ii\alpha}(\partial_xw)(x).
\end{equation}
Every Laplace eigenspace is the orthogonal direct sum of its
intersections with these Fourier mode subspaces.
\end{proposition}

\begin{proof}
For a smooth $f_a\in\mathcal H_a$, the vertical character condition
\eqref{eq:character-gamma2} makes $\exp(-\ii ahy/a_h)f_a(x,y)$
$2\pi a_h$-periodic in $y$. Its ordinary Fourier expansion is
\[
 \e^{-\ii ahy/a_h}f_a(x,y)
 =\sum_{k\in\Z}w_{a,k}(x)\e^{\ii ky/a_h}.
\]
Multiplying back by $\e^{\ii ahy/a_h}$ gives
\[
 f_a(x,y)=\sum_{k\in\Z}w_{a,k}(x)\e^{\ii\eta_{a,k}y},
 \qquad \eta_{a,k}=\frac{k+ah}{a_h}.
\]
Comparing Fourier coefficients in \eqref{eq:character-gamma1} gives
\[
 \e^{\ii\eta_{a,k}d_y}w_{a,k}(x+P)
 =\e^{2\pi\ii aq}w_{a,k}(x).
\]
Hence
\[
 w_{a,k}(x+P)
 =\e^{\ii(2\pi aq-\eta_{a,k}d_y)}w_{a,k}(x)
 =\e^{\ii\alpha_{a,k}}w_{a,k}(x).
\]
This proves the first boundary condition in
\eqref{eq:quasiperiodic-bc}; differentiation gives the second.
Applying \eqref{eq:conformal-laplacian} to a single mode yields
\eqref{eq:weighted-SL}. Conversely, a solution with these boundary
conditions gives a smooth eigenfunction with character $\widehat\chi_a$ and
hence descends to $Q_c^h$.

The rectangle $[0,P)\times[0,2\pi a_h)$ is a measurable fundamental
domain for $\Gamma_0$: first reduce $x$ using $\gamma_1$, then reduce $y$
using $\gamma_2$. For a smooth function $f$ on $Q_c^h$, write $f_a$ for its character
components and $w_{a,k}$ for their Fourier coefficients as above.
The character factors have modulus one, so $|f_a|^2$ is
$\Gamma_0$-periodic and descends to $\R^2/\Gamma_0$.
The conformal metric induces the area measure
$\dd A=\rho(x)^2\dd x\dd y$ on this quotient.
Since $Q_c^h\to\R^2/\Gamma_0$ is an $N$-sheeted local isometry,
integration of the lifted function gives
\[
 \begin{aligned}
 \|f_a\|_{L^2(Q_c^h)}^2
 &=\int_{Q_c^h}|f_a|^2\dd A_{g_c^h}\\
 &=N\int_{\R^2/\Gamma_0}|f_a|^2\dd A\\
 &=N\int_0^P\rho(x)^2
   \int_0^{2\pi a_h}|f_a(x,y)|^2\dd y\dd x.
 \end{aligned}
\]
In the middle integral, $|f_a|^2$ denotes the descended function.
For fixed $a$, the frequencies satisfy
$\eta_{a,k}-\eta_{a,k'}=(k-k')/a_h$. Parseval's identity in $y$
therefore yields
\[
 \int_0^{2\pi a_h}|f_a(x,y)|^2\dd y
 =2\pi a_h\sum_{k\in\Z}|w_{a,k}(x)|^2.
\]
Substituting and using the orthogonality of the character spaces gives
\[
 \begin{aligned}
 \|f\|_{L^2(Q_c^h)}^2
 &=\sum_{a=0}^{N-1}\|f_a\|_{L^2(Q_c^h)}^2\\
 &=2\pi a_hN\sum_{a=0}^{N-1}\sum_{k\in\Z}\int_0^P
 |w_{a,k}(x)|^2\rho(x)^2\dd x.
 \end{aligned}
\]
By density and Parseval's identity, this formula holds for every
$f\in L^2(Q_c^h;\C)$.
It gives the complete orthogonal decomposition into mode subspaces.

On smooth functions, the Fourier projections preserve the character
conditions and commute with the lifted Laplacian because $\rho$ is
independent of $y$. Each projection therefore preserves every Laplace eigenspace. The
Fourier coefficients of an eigenfunction satisfy \eqref{eq:weighted-SL}
with the corresponding boundary phases. Restricting the complete mode
decomposition to each eigenspace proves the assertion.
\end{proof}

\section{Lam\'e--Floquet analysis and single-mode counting}\label{sec:single-mode-analysis}

Throughout this section, $\beta\in(0,\pi/2)$, and we use
$\zminb,\zmaxb,m,P,\rho$ as defined in
Proposition~\ref{prop:common-conformal-factor}. We consider a Fourier frequency $\eta\in\R$ and a quasiperiodic
phase $\alpha$, understood modulo $2\pi$; for the global
quotient these parameters are the values $(\eta_{a,k},\alpha_{a,k})$
from Proposition~\ref{prop:mode-separation}.

\subsection{Reduction to the Lam\'e operator}

In the separated equation, varying the Laplace eigenvalue also varies
the coefficient of the elliptic potential. The number of eigenvalues
below $2$ is the negative index of the quadratic form obtained by
subtracting twice the squared weighted norm from the form of the
separated operator. This fixes the coefficient of the potential and
reduces the problem to counting eigenvalues of a Lam\'e operator.

For fixed $(\eta,\alpha)$, the weighted problem
\eqref{eq:weighted-SL}--\eqref{eq:quasiperiodic-bc} is the eigenvalue
problem $\mathcal L_{\eta,\alpha}w=\mu w$ for
\[
 \mathcal L_{\eta,\alpha}w:=\rho^{-2}(-\partial_x^2 w+\eta^2w)
 \quad\text{in}\quad
 L^2\bigl((0,P),\rho(x)^2\dd x\bigr),
\]
with domain
\[
 \begin{aligned}
 \operatorname{Dom}(\mathcal L_{\eta,\alpha}):=\{w\in H^2(0,P;\C):\;&
 w(P)=\e^{\ii\alpha}w(0),\\
 &(\partial_x w)(P)=\e^{\ii\alpha}(\partial_x w)(0)\}.
 \end{aligned}
\]
This operator is self-adjoint and has compact resolvent.

For $T>0$, use the form-domain notation
\[
 H^1_\alpha(0,T)
 :=\{v\in H^1(0,T;\C):v(T)=\e^{\ii\alpha}v(0)\}.
\]
On $H^1_\alpha(0,P)$, the quadratic form associated with
$\mathcal L_{\eta,\alpha}-2$ is
\begin{equation}\label{eq:threshold-form}
 \mathfrak q_{\eta,\alpha}[w]
 =\int_0^P\left(|\partial_x w|^2+\eta^2|w|^2-2\rho^2|w|^2\right)\dd x.
\end{equation}

Set $\tau=\zmaxb x$ and define
$\widetilde w(\tau):=w(\tau/\zmaxb)$. Then
\[
 \partial_xw(x)=\zmaxb(\partial_\tau\widetilde w)(\zmaxb x),
 \qquad
 \partial_x^2w(x)=\zmaxb^2(\partial_\tau^2\widetilde w)(\zmaxb x).
\]
The least period of the conformal factor becomes
$T=\zmaxb P=2K(\sqrt m)$, so the boundary phase is unchanged.
Using \eqref{eq:rho-dn}, the separated equation becomes
\[
 -\partial_\tau^2\widetilde w+\mu m\sn^2(\tau\mid m)\widetilde w
 =\left(\mu-\frac{\eta^2}{\zmaxb^2}\right)\widetilde w.
\]
At the fixed threshold $\mu=2$, the coefficient of the elliptic
potential becomes $2m$, giving the classical Lam\'e equation
\begin{equation}\label{eq:threshold-lame-equation}
 A_m\widetilde w=E(\eta)\widetilde w,
 \qquad
 A_m:=-\partial_\tau^2+2m\sn^2(\tau\mid m),
\end{equation}
where
\begin{equation}\label{eq:E-eta}
 E(\eta)
 :=2-\frac{\eta^2}{\zmaxb^2}
 =2-\frac{2\eta^2}{1+\cos\beta}.
\end{equation}
The boundary conditions become
\begin{equation}\label{eq:lame-quasiperiodic-bc}
 \widetilde w(2K(\sqrt m))=\e^{\ii\alpha}\widetilde w(0),
 \qquad
 (\partial_\tau \widetilde w)(2K(\sqrt m))=\e^{\ii\alpha}(\partial_\tau \widetilde w)(0).
\end{equation}
The notation $A_m$ denotes the differential expression in
\eqref{eq:threshold-lame-equation}. For each $\alpha\in\R$, let
$A_m(\alpha)$ be the operator $A_m(\alpha)v=A_mv$ in $L^2(0,T;\C)$,
where $T=2K(\sqrt m)$, with domain
\[
 \operatorname{Dom}(A_m(\alpha))
 =\{v\in H^2(0,T;\C):v(T)=\e^{\ii\alpha}v(0),\quad
 v'(T)=\e^{\ii\alpha}v'(0)\}.
\]
These quasiperiodic boundary conditions and the real potential make
$A_m(\alpha)$ self-adjoint. Its quadratic form has domain
$H^1_\alpha(0,T)$. Since the potential is bounded and nonnegative,
the form norm is equivalent to the $H^1$ norm. The compact embedding
$H^1_\alpha(0,T)\hookrightarrow L^2(0,T;\C)$ therefore gives compact
resolvent.

Let $I_\beta(\eta,\alpha)$ denote the number of eigenvalues $\mu<2$ of
$\mathcal L_{\eta,\alpha}$, counted with multiplicity in the complex Hilbert space.
For an admissible pair $(a,k)$, $I_\beta(\eta_{a,k},\alpha_{a,k})$
is the contribution of that mode to $\mathcal N(2)$.

We write $\operatorname{ind}_{-}$ for the number of negative eigenvalues
counted with multiplicity, equivalently the maximal dimension of a
subspace on which the associated quadratic form is negative definite.

\begin{proposition}\label{prop:lame-equivalence}
For every $(\eta,\alpha)$,
\begin{equation*}
 I_\beta(\eta,\alpha)
 =\operatorname{ind}_{-}\bigl(A_m(\alpha)-E(\eta)\bigr).
\end{equation*}
Equivalently, this is the number of eigenvalues of $A_m(\alpha)$
below $E(\eta)$, counted with multiplicity.
\end{proposition}

\begin{proof}
The eigenfunctions of $\mathcal L_{\eta,\alpha}$ form an orthonormal
basis in $L^2((0,P),\rho^2\dd x)$. In this basis the quadratic form
\eqref{eq:threshold-form} is diagonal, with coefficient $\mu-2$ on an
eigenfunction of eigenvalue $\mu$. Its negative index therefore equals
the number of weighted Sturm--Liouville eigenvalues below $2$.

The map $w\mapsto\widetilde w$ is a linear isomorphism from
$H^1_\alpha(0,P)$ onto $H^1_\alpha(0,2K(\sqrt m))$. Under the preceding
change of variables, using \eqref{eq:rho-dn},
$\dn^2=1-m\sn^2$, and \eqref{eq:E-eta}, the quadratic form
\eqref{eq:threshold-form} becomes
\begin{align*}
 \mathfrak q_{\eta,\alpha}[w]
 &=\zmaxb\int_0^{2K(\sqrt m)}
 \left(
 |\partial_\tau \widetilde w|^2+\frac{\eta^2}{\zmaxb^2}|\widetilde w|^2
 -2\dn^2(\tau\mid m)|\widetilde w|^2
 \right)\dd\tau\\
 &=\zmaxb\int_0^{2K(\sqrt m)}
 \left(
 |\partial_\tau \widetilde w|^2+2m\sn^2(\tau\mid m)|\widetilde w|^2
 -E(\eta)|\widetilde w|^2
 \right)\dd\tau.
\end{align*}
The change of variables and the positive factor $\zmaxb$ give a
dimension-preserving correspondence between the negative subspaces of
the two forms. Their negative indices are therefore equal in the
respective weighted and unweighted Hilbert spaces, proving the formula.
\end{proof}

\subsection{Floquet discriminant and Bloch solutions}

For a fixed Fourier mode, $E(\eta)$ is the cutoff for the count.
We study the Lam\'e equation with an independent spectral parameter
$\varepsilon$, keeping $m$ fixed, and count the eigenvalues satisfying
$\varepsilon<E(\eta)$. The Floquet multipliers determine a
phase only modulo $2\pi$. Counting eigenvalues along a spectral band
requires a continuous real phase. We construct explicit Bloch solutions
to determine this phase and its limits at the band edges.

For the equation
\begin{equation}\label{eq:lame-bloch-equation}
 -\partial_\tau^2\psi+2m\sn^2(\tau\mid m)\psi=\varepsilon\psi,
 \qquad \varepsilon\in\R,
\end{equation}
let $F_m(\tau,\varepsilon)$ be the fundamental matrix defined by
\[
 \partial_\tau F_m=
 \begin{pmatrix}0&1\\2m\sn^2(\tau\mid m)-\varepsilon&0\end{pmatrix}F_m,
 \qquad F_m(0,\varepsilon)=I_2.
\]
Here $I_2$ is the $2\times2$ identity matrix.
The monodromy matrix $M_m(\varepsilon):=F_m(T,\varepsilon)$ acts on
the initial data of each solution by
\[
 M_m(\varepsilon)\binom{\psi(0)}{\psi'(0)}
   =\binom{\psi(T)}{\psi'(T)},\qquad T=2K(\sqrt m).
\]
Its eigenvalues are
called Floquet multipliers. A nonzero solution satisfying
\[
 \psi(\tau+T)=\zeta\psi(\tau),\qquad
 \partial_\tau\psi(\tau+T)=\zeta\partial_\tau\psi(\tau)
\]
is a Bloch solution with multiplier $\zeta$.
Define the Floquet discriminant by
\begin{equation}\label{eq:hill-discriminant}
 \mathcal D_m(\varepsilon):=\operatorname{tr}M_m(\varepsilon).
\end{equation}
For differentiable functions $u,v$, define their Wronskian with respect
to $\tau$ by
\[
 W_\tau(u,v):=u\,\partial_\tau v-(\partial_\tau u)v.
\]
If $u,v$ solve \eqref{eq:lame-bloch-equation} for the same $\varepsilon$, then
$\partial_\tau W_\tau(u,v)=0$. Applied to the normalized fundamental
solutions, this gives $\det M_m(\varepsilon)=1$.
Hence the quasiperiodic condition is equivalent to
\[
 \det(M_m(\varepsilon)-\e^{\ii\alpha}I_2)
 =\e^{2\ii\alpha}-\mathcal D_m(\varepsilon)\e^{\ii\alpha}+1=0,
\]
or
\begin{equation}\label{eq:floquet-discriminant-criterion}
 \varepsilon\in\Spec(A_m(\alpha))
 \quad\Longleftrightarrow\quad \mathcal D_m(\varepsilon)=2\cos\alpha.
\end{equation}
Set $V(\tau)=2m\sn^2(\tau\mid m)$. To compute the change in argument
over one period, we seek a solution of the form
$\psi=\sqrt{A}\,\e^{\ii\phi}$, where $A=|\psi|^2$ is positive and
$T$-periodic, and $\phi(\tau,\varepsilon)$ is a continuous real argument of $\psi$.
The imaginary and real parts of
$\partial_\tau^2\psi=(V-\varepsilon)\psi$ give
\begin{equation}\label{eq:lame-phase-current}
 \partial_\tau(A\partial_\tau\phi)=0,
 \qquad A\partial_\tau\phi=C,
\end{equation}
and
\begin{equation}\label{eq:lame-amplitude-equation}
 \frac12A\partial_\tau^2A
 -\frac14(\partial_\tau A)^2-C^2
 =(V-\varepsilon)A^2.
\end{equation}
Here $C=\operatorname{Im}(\overline\psi\,\partial_\tau\psi)$ is constant
in $\tau$, and $W_\tau(\overline\psi,\psi)=2\ii C$.
Since $\partial_\tau\phi=C/A$, we choose $C>0$ to obtain
an increasing argument.
Differentiating \eqref{eq:lame-amplitude-equation} and using
$A>0$ yields the linear equation
\begin{equation}\label{eq:lame-squared-amplitude}
 \partial_\tau^3A
 -4(V-\varepsilon)\partial_\tau A
 -2(\partial_\tau V)A=0.
\end{equation}
This is also the equation satisfied by the product of two solutions of
the Lam\'e equation. Reconstruction from a product and the Wronskian of
its two factors is the classical Hermite method recalled in the proof of
\cite[Proposition~3.1]{HaeseHillHallnasVeselov2017}; here the product is
$\overline\psi\psi=A$.

Set $u(\tau)=\sn^2(\tau\mid m)$. The identities
\eqref{eq:jacobi-identities} give
\[
 (\partial_\tau u)^2=4u(1-u)(1-mu),\qquad
 \partial_\tau^2u=2-4(1+m)u+6mu^2.
\]
Their polynomial form permits an affine solution $b+du$ of
\eqref{eq:lame-squared-amplitude}. Substitution reduces that equation to
\[
 4\bigl(d(\varepsilon-1-m)-mb\bigr)\partial_\tau u=0.
\]
Since $u$ is nonconstant, $mb=d(\varepsilon-1-m)$. Normalizing $d=m$
therefore gives the auxiliary function
\[
 r_m(\tau,\varepsilon)
 :=\varepsilon-1-m+m\sn^2(\tau\mid m).
\]
The third-order equation implies
\[
 \begin{aligned}
 &\partial_\tau\!\left(
 \frac12r_m\partial_\tau^2r_m-\frac14(\partial_\tau r_m)^2
 -(V-\varepsilon)r_m^2\right)\\
 &\qquad=\frac{r_m}{2}\left(
 \partial_\tau^3r_m-4(V-\varepsilon)\partial_\tau r_m
 -2(\partial_\tau V)r_m\right)=0.
 \end{aligned}
\]
Thus the expression in parentheses on the first line is constant in $\tau$.
At $\tau=0$, one has $r_m=b=\varepsilon-1-m$,
$\partial_\tau r_m=0$, and $\partial_\tau^2r_m=2m$, so this constant is
\[
 mb+\varepsilon b^2
 =(\varepsilon-m)(\varepsilon-1)(\varepsilon-1-m).
\]
Thus $r_m$ satisfies \eqref{eq:lame-amplitude-equation} with $C^2$
equal to this product.
For $m<\varepsilon<1$ one has $r_m<0$, whereas for $\varepsilon>1+m$
one has $r_m>0$. Since \eqref{eq:lame-amplitude-equation} is invariant
under $A\mapsto-A$, the choice $A=|r_m|$
gives a positive squared amplitude on both intervals. Set
\begin{equation}\label{eq:lame-bloch-amplitude}
 \begin{split}
 R_m(\tau,\varepsilon)&:=|r_m(\tau,\varepsilon)|>0,\\
 C_m(\varepsilon)&:=\sqrt{(\varepsilon-m)(\varepsilon-1)(\varepsilon-1-m)}>0.
 \end{split}
\end{equation}
Using \eqref{eq:lame-phase-current} with $A=R_m$ and $C=C_m$,
and fixing $\phi(0,\varepsilon)=0$, gives the solution
\begin{equation}\label{eq:explicit-positive-bloch}
 \psi_\varepsilon(\tau):=\sqrt{R_m(\tau,\varepsilon)}
 \exp\!\left(\ii C_m(\varepsilon)\int_0^\tau\frac{\dd t}{R_m(t,\varepsilon)}\right)
\end{equation}
of $A_m\psi_\varepsilon=\varepsilon\psi_\varepsilon$. Moreover,
\begin{equation}\label{eq:bloch-current-wronskian}
 W_\tau(\overline{\psi_\varepsilon},\psi_\varepsilon)
 =2\ii C_m(\varepsilon)\ne0.
\end{equation}
Consequently, $\psi_\varepsilon$ and its conjugate are linearly independent.
The $T$-periodicity of $R_m$ gives
\[
 \psi_\varepsilon(\tau+T)=\zeta(\varepsilon)\psi_\varepsilon(\tau),\qquad
 (\partial_\tau \psi_\varepsilon)(\tau+T)=\zeta(\varepsilon)(\partial_\tau \psi_\varepsilon)(\tau),
\]
where
\[
 \zeta(\varepsilon)=\exp\!\left(\ii C_m(\varepsilon)\int_0^T
 \frac{\dd t}{R_m(t,\varepsilon)}\right),\qquad |\zeta(\varepsilon)|=1.
\]

\subsection{Spectral bands and the frequency bound}

Let $A_m^{\mathrm{line}}$ denote the operator
$-\partial_\tau^2+2m\sn^2(\tau\mid m)$ in $L^2(\R;\C)$ with domain
$H^2(\R;\C)$. It is self-adjoint because its potential is real and bounded.
To identify the eigenvalues corresponding to the explicit solutions, we recall the
required consequences of periodic Sturm--Liouville theory. With the
Floquet discriminant \eqref{eq:hill-discriminant}, the band ordering
and nodal counts in \cite[Section~5.6, Theorems~5.33 and~5.37]{Teschl2012}
take the form stated in parts~(1)--(2) below. Part~(3) is the Floquet
spectral characterization for periodic Schr\"odinger operators
\cite{Eastham1973}.

\begin{lemma}
\label{lem:periodic-spectral-input}
For $0<m<1$, let $E_0$ be the lowest eigenvalue of $A_m(0)$, and let $E_1\le E_2$
be the first two eigenvalues of $A_m(\pi)$, counted with multiplicity.
Then $E_0<E_1\le E_2$, and the following statements hold.
\begin{enumerate}
\item $E_0$ is simple. A nonzero real periodic eigenfunction has no
zeros in $[0,T)$ if and only if its eigenvalue is $E_0$.
A nonzero real antiperiodic eigenfunction has exactly one zero in
$[0,T)$ if and only if its eigenvalue is $E_1$ or $E_2$.
If $E_1<E_2$, both antiperiodic eigenvalues are simple.
\item The discriminant satisfies
\[
 \begin{aligned}
 \mathcal D_m(\varepsilon)&>2 &&(\varepsilon<E_0),\\
 |\mathcal D_m(\varepsilon)|&<2 &&(E_0<\varepsilon<E_1),\\
 \mathcal D_m(\varepsilon)&<-2 &&(E_1<\varepsilon<E_2),
 \end{aligned}
\]
with $\mathcal D_m(E_0)=2$ and
$\mathcal D_m(E_1)=\mathcal D_m(E_2)=-2$.
\item The whole-line spectrum is
\begin{equation}\label{eq:whole-line-floquet-criterion}
 \Spec(A_m^{\mathrm{line}})
 =\{\varepsilon\in\R:|\mathcal D_m(\varepsilon)|\le2\}
 =\bigcup_{\alpha\in[0,2\pi)}\Spec(A_m(\alpha)).
\end{equation}
\end{enumerate}
\end{lemma}

The intervals comprising the whole-line spectrum below are its two
connected components; the intervening open interval is a spectral gap.
We identify its endpoints by zero counts.

\begin{proposition}
\label{prop:lame-floquet-basics}
Let $0<m<1$. Then
\begin{equation}\label{eq:lame-spectrum}
 \Spec(A_m^{\mathrm{line}})
 =\bigcup_{\alpha\in[0,2\pi)}\Spec(A_m(\alpha))
 =[m,1]\cup[1+m,\infty).
\end{equation}
The table lists the finite band edges and the corresponding eigenfunctions
on $[0,T]$ for periodic (multiplier $+1$) or antiperiodic
(multiplier $-1$) boundary conditions.
\begin{center}
\begin{tabular}{c c c}
\toprule
Spectral parameter & Eigenfunction & $2K(\sqrt m)$-multiplier \\
\midrule
$m$ & $\dn(\tau\mid m)$ & $+1$ \\
$1$ & $\cn(\tau\mid m)$ & $-1$ \\
$1+m$ & $\sn(\tau\mid m)$ & $-1$ \\
\bottomrule
\end{tabular}
\end{center}

Each displayed eigenvalue is simple under the indicated periodic or
antiperiodic boundary conditions.
\end{proposition}

\begin{proof}
Differentiating the identities \eqref{eq:jacobi-identities} gives
\[
 \begin{aligned}
 \partial_\tau^2\dn&=(2m\sn^2-m)\dn,\\
 \partial_\tau^2\cn&=(2m\sn^2-1)\cn,\\
 \partial_\tau^2\sn&=(2m\sn^2-1-m)\sn,
 \end{aligned}
\]
where all elliptic functions have argument $(\tau\mid m)$.
Thus these functions solve the Lam\'e equation at the spectral parameters $m$, $1$,
and $1+m$, respectively. These classical solutions are also recorded
in \cite[Section~5, Eqs.~(20)--(22) and Proposition~17]{PenskoiLawson2012}.
Translation by $T=2K(\sqrt m)$ leaves $\dn$ unchanged and changes
the signs of $\cn$ and $\sn$, giving the displayed multipliers.

The function $\dn$ is positive, while the only zero of $\cn$ in
$[0,T)$ is $K(\sqrt m)$ and the only zero of $\sn$ there is $0$.
Lemma~\ref{lem:periodic-spectral-input} therefore identifies
$E_0=m$, $E_1=1$, and $E_2=1+m$. In particular, $E_0$ is simple,
and the strict inequality $1<1+m$ makes both antiperiodic
eigenvalues simple. The discriminant inequalities in the lemma
show that $[m,1]$ is the first spectral band and $(1,1+m)$ is a
gap, with no spectrum below $m$.

For every $\varepsilon>1+m$, the solution
\eqref{eq:explicit-positive-bloch} has a multiplier $\zeta(\varepsilon)$
of modulus one. Since $\det M_m(\varepsilon)=1$, the other multiplier
is $\zeta(\varepsilon)^{-1}$, and hence
\[
 \mathcal D_m(\varepsilon)
 =\zeta(\varepsilon)+\zeta(\varepsilon)^{-1}
 =2\operatorname{Re}\zeta(\varepsilon)\in[-2,2].
\]
Lemma~\ref{lem:periodic-spectral-input}(3), equivalently
\eqref{eq:whole-line-floquet-criterion}, therefore places every such
value of $\varepsilon$ in the spectrum of $A_m^{\mathrm{line}}$. The band edges themselves have multipliers
$\pm1$ and also belong to the spectrum. This proves
\eqref{eq:lame-spectrum}.
\end{proof}

Thus $(1,1+m)$ is the unique bounded open spectral gap; this is the
one-gap property of $A_m$.

\begin{proposition}\label{prop:sharp-cutoff}
If $I_\beta(\eta,\alpha)>0$, then
\begin{equation*}
 |\eta|<1.
\end{equation*}
For a quotient mode $(\eta,\alpha)=(\eta_{a,k},\alpha_{a,k})$,
the necessary condition $|\eta|<1$ becomes
\begin{equation}\label{eq:k-cutoff}
 |k+a h|<a_h.
\end{equation}
At $|\eta|=1$ the mode count is zero. The bound is optimal among all
phases: for $\alpha=0$, one has $I_\beta(\eta,0)>0$ whenever $|\eta|<1$.
\end{proposition}

\begin{proof}
For every phase, \eqref{eq:lame-spectrum} gives
\[
 \Spec(A_m(\alpha))\subset\Spec(A_m^{\mathrm{line}})\subset[m,\infty).
\]
Since $A_m(\alpha)$ is self-adjoint, it follows that $A_m(\alpha)\ge m$.
Proposition~\ref{prop:lame-equivalence} therefore implies that a positive
mode count requires $E(\eta)>m$. Since
\[
 E(\eta)-m=\frac{1-\eta^2}{\zmaxb^2}
\]
by \eqref{eq:key-normalization}, this is equivalent to $|\eta|<1$;
at $|\eta|=1$ the negative index is zero. Formula~\eqref{eq:eta-alpha}
gives \eqref{eq:k-cutoff}. For $\alpha=0$, the periodic eigenfunction
$\dn(\tau\mid m)$ has eigenvalue $m$, and hence contributes whenever
$|\eta|<1$, proving optimality.
\end{proof}

Using $2-m=1/\zmaxb^2$ and $\zmaxb^2(1-m)=\zminb^2$, we have
\[
 \begin{aligned}
 E(\eta)-m&=\frac{1-\eta^2}{\zmaxb^2},\\
 E(\eta)-1&=\frac{\zmaxb^2-\eta^2}{\zmaxb^2},\\
 E(\eta)-(1+m)&=\frac{\zminb^2-\eta^2}{\zmaxb^2}.
 \end{aligned}
\]
Since $\zmaxb^2>0$ and $E(\eta)\le2$, these identities give, for $|\eta|<1$,
\begin{align}
 E(\eta)\in(m,1]
 &\iff \zmaxb\le|\eta|<1,\notag\\
 E(\eta)\in(1,1+m)
 &\iff \zminb<|\eta|<\zmaxb,\label{eq:energy-frequency-regions}\\
 E(\eta)\in[1+m,2]
 &\iff 0\le|\eta|\le \zminb.\notag
\end{align}

\subsection{Continuous Floquet phases and their ranges}

\begin{definition}\label{def:continuous-floquet-phases}
For $\varepsilon\in(m,1)\cup(1+m,\infty)$, define the real phase
\begin{equation}\label{eq:explicit-real-phase}
 \Theta(\varepsilon):=\phi(T,\varepsilon)-\phi(0,\varepsilon)
 =C_m(\varepsilon)\int_0^T\frac{\dd\tau}{R_m(\tau,\varepsilon)},
\end{equation}
where $R_m,C_m$ are given by \eqref{eq:lame-bloch-amplitude}.
Restrict this phase to the intervals relevant to the count,
defining $\Theta_1:[m,1]\to\R$ and $\Theta_2:[1+m,2]\to\R$ by
\[
 \Theta_1(\varepsilon)=\Theta(\varepsilon)\quad(m<\varepsilon<1),\qquad
 \Theta_2(\varepsilon)=\Theta(\varepsilon)\quad(1+m<\varepsilon\le2),
\]
with endpoint values
\[
 \Theta_1(m)=0,\qquad \Theta_1(1)=\pi,\qquad
 \Theta_2(1+m)=\pi.
\]
\end{definition}

\begin{lemma}
\label{lem:standard-floquet-phase}
The functions $\Theta_1:[m,1]\to\R$ and
$\Theta_2:[1+m,2]\to\R$ are continuous, and
\[
 \mathcal D_m(\varepsilon)=
 \begin{cases}
  2\cos\Theta_1(\varepsilon),&\varepsilon\in[m,1],\\
  2\cos\Theta_2(\varepsilon),&\varepsilon\in[1+m,2].
 \end{cases}
\]
On each interval the multipliers are $\e^{\pm\ii\Theta_j(\varepsilon)}$,
with $j=1,2$, respectively.
\end{lemma}

\begin{proof}
In the interiors of the two intervals, the explicit solution
\eqref{eq:explicit-positive-bloch} and its complex conjugate have
multipliers $\exp(\pm\ii\Theta(\varepsilon))$ and are independent
by \eqref{eq:bloch-current-wronskian}. Their multipliers therefore
sum to $\mathcal D_m(\varepsilon)=2\cos\Theta(\varepsilon)$.
The same argument applies at $\varepsilon=2$.

As $\varepsilon\downarrow m$,
$R_m$ converges to $\dn^2$, which is bounded away from zero,
and $C_m(\varepsilon)\to0$, so $\Theta_1(\varepsilon)\to0$.
For the other endpoints, put $\sigma=1-\varepsilon$ on the first band
and $\sigma=\varepsilon-1-m$ on the second. As $\sigma\downarrow0$,
we have, respectively,
\[
 \begin{array}{ll}
 R_m=\sigma+m\cn^2(\tau\mid m),
 &C_m\sim\sqrt{m(1-m)\sigma},\\
 R_m=\sigma+m\sn^2(\tau\mid m),
 &C_m\sim\sqrt{m\sigma}.
 \end{array}
\]
The Jacobi expansions at the corresponding zeros are
\[
 \cn(K(\sqrt m)+t\mid m)=-\sqrt{1-m}\,t+O(t^3),\qquad
 \sn(t\mid m)=t+O(t^3).
\]
By periodicity, the integral over $[0,T]$ can be evaluated over a
period centered at the zero: $[0,T]$ in the first case and
$[-T/2,T/2]$ in the second.
In each case the limiting denominator has exactly one zero in this
interval. Write $t=\tau-K(\sqrt m)$ in the first case and $t=\tau$
in the second. Near $t=0$,
\[
 R_m=\sigma+\kappa t^2+O(t^4),
\]
with $\kappa=m(1-m)$ in the first case and $\kappa=m$ in the second. Both sides of the zero therefore contribute to the
period integral.
Rescaling $t=\sqrt{\sigma/\kappa}\,u$ in a neighborhood of the zero gives
\[
 \int_0^T\frac{\dd\tau}{R_m(\tau,\varepsilon)}
 \sim\frac{\pi}{\sqrt{\kappa\sigma}},\qquad\sigma\downarrow0.
\]
Indeed, the rescaled integrand converges to $(1+u^2)^{-1}$ and is
bounded by a constant multiple of it; the integral away from the zero
stays bounded. Hence
\[
 \lim_{\varepsilon\uparrow1}\Theta(\varepsilon)=\pi,\qquad
 \lim_{\varepsilon\downarrow1+m}\Theta(\varepsilon)=\pi.
\]
Together with $\lim_{\varepsilon\downarrow m}\Theta(\varepsilon)=0$, these limits show
that the prescribed endpoint values make $\Theta_1$ and $\Theta_2$
continuous on $[m,1]$ and $[1+m,2]$, respectively. The discriminant
identity extends to the band edges by continuity.
\end{proof}

\begin{lemma}\label{lem:phase-monotonicity}
On each of $(m,1)$ and $(1+m,\infty)$, the real phase defined by
\eqref{eq:explicit-real-phase} is strictly increasing.
In particular, $\Theta_1$ and $\Theta_2$ are strictly increasing on
$[m,1]$ and $[1+m,2]$, respectively.
\end{lemma}

\begin{proof}
Fix $m$, so that $T=2K(\sqrt m)$ is independent of $\varepsilon$, and work on
either open interval in Definition~\ref{def:continuous-floquet-phases}.
Use the explicit solution $\psi(\tau,\varepsilon)=\psi_\varepsilon(\tau)$ from
\eqref{eq:explicit-positive-bloch}. It is smooth in $\varepsilon$ and
satisfies the Bloch conditions with
$\zeta(\varepsilon)=\e^{\ii\Theta(\varepsilon)}$.
Let
\[
 W(\tau,\varepsilon)
 :=W_\tau(\overline\psi,\partial_\varepsilon\psi).
\]
Set $V(\tau)=2m\sn^2(\tau\mid m)$.
Since
\[
 \begin{aligned}
 \partial_\tau^2\psi&=(V-\varepsilon)\psi,\\
 \partial_\varepsilon\partial_\tau^2\psi&=(V-\varepsilon)\partial_\varepsilon\psi-\psi,
 \end{aligned}
\]
we obtain
\[
 \begin{aligned}
 \partial_\tau W
 &=\overline\psi\,\partial_\varepsilon\partial_\tau^2\psi
   -\overline{\partial_\tau^2\psi}\,\partial_\varepsilon\psi\\
 &=-|\psi|^2.
 \end{aligned}
\]
Differentiating the two Bloch endpoint conditions and using $|\zeta|=1$ gives
\[
 \begin{aligned}
 W(T,\varepsilon)-W(0,\varepsilon)
 &=\overline\zeta\,\partial_\varepsilon\zeta
   \bigl(\overline{\psi(0)}(\partial_\tau \psi)(0)
         -\overline{(\partial_\tau \psi)(0)}\psi(0)\bigr)\\
 &=(\ii\partial_\varepsilon\Theta(\varepsilon))(2\ii C_m(\varepsilon))
 =-2\partial_\varepsilon\Theta(\varepsilon)C_m(\varepsilon).
 \end{aligned}
\]
Integration therefore yields
\[
 2\partial_\varepsilon\Theta(\varepsilon)C_m(\varepsilon)=\int_0^T|\psi(\tau,\varepsilon)|^2\dd\tau>0.
\]
Thus $\partial_\varepsilon\Theta(\varepsilon)>0$ on both open intervals. Continuity at the
band edges gives the assertions on the closed domains.
\end{proof}

To count the solutions of $\e^{\pm\ii\Theta(\varepsilon)}=\e^{\ii\alpha}$
we also need the range of $\Theta$. Since $E(\eta)\le2$, it remains to determine $\Theta_2(2)$.
We compare the Bloch argument with the longitude of the associated catenoid.

Write $z_\beta$ and
$\lambda_\beta$ for the height and longitude of the associated catenoid $X_{\frac12\sin\beta}^{0}$, and let $s_\beta$ denote its profile
arclength. Its conformal coordinate $x_\beta$, normalized as in
Section~\ref{sec:geometric-reduction}, satisfies
\[
 \frac{\dd x_\beta}{\dd s_\beta}=\frac{1}{z_\beta(s_\beta)}
\]
by \eqref{eq:x-direct-definition} with $h=0$.
Replacing the arclength argument by $s_\beta-\pi/4$ in the height formula
\cite[Eq.~(3.13)]{Castro2024} puts a minimum at $s_\beta=0$.
The longitude equation \cite[Eq.~(3.12)]{Castro2024}, with
$c=\tfrac12\sin\beta$ and additive constant chosen so that $\lambda_\beta(0)=0$,
then gives
\begin{equation}\label{eq:catenary-height}
 \begin{gathered}
 z_\beta(s_\beta)=\sqrt{\frac{1-\cos\beta\cos(2s_\beta)}{2}},\\
 (\partial_{s_\beta}\lambda_\beta)(s_\beta)
 =\frac{\sin\beta}{2z_\beta(s_\beta)(1-z_\beta(s_\beta)^2)},
 \qquad \lambda_\beta(0)=0.
 \end{gathered}
\end{equation}
The parametrization \eqref{eq:global-helicoidal-parametrization} becomes
\begin{equation}\label{eq:catenoid-parametrization}
 X_{\frac12\sin\beta}^{0}(s_\beta,t)
 =\left(\sqrt{1-z_\beta(s_\beta)^2}\,\e^{\ii\lambda_\beta(s_\beta)},\ z_\beta(s_\beta)\e^{\ii t}\right).
\end{equation}
Its least height period is $\pi$, and the normalized longitude increment is
\begin{equation}\label{eq:q-beta-profile-increment}
 q_\beta
 =\frac{\lambda_\beta(s_\beta+\pi)-\lambda_\beta(s_\beta)}{2\pi}.
\end{equation}
Applying the range formula of Ge--Li
\cite[Lemma~3.15, Eq.~(3.18)]{GeLi2026} at $h=0$ and
$c=\tfrac12\sin\beta\in(0,1/2)$ gives
\begin{equation}\label{eq:otsuki-range}
 \frac12<q_\beta<\frac1{\sqrt2}.
\end{equation}

\begin{proposition}\label{prop:rotational-coordinate-multiplier}
For the Lam\'e operator determined by the catenoid parameter
$\beta$, the phase function $\Theta_2$ satisfies
\begin{equation}\label{eq:phase-otsuki-identification}
 \Theta_2(2)=2\pi q_\beta,
\end{equation}
and the corresponding Floquet multipliers are
\begin{equation*}
 \exp\bigl(\pm2\pi\ii q_\beta\bigr).
\end{equation*}
The multipliers are taken over the period $T=2K(\sqrt m)$. Moreover,
\[
 \pi<\Theta_2(\varepsilon)\le\Theta_2(2)<\sqrt2\,\pi<2\pi,
 \qquad 1+m<\varepsilon\le2,
\]
and $|\mathcal D_m(\varepsilon)|<2$ throughout this interval.
\end{proposition}

\begin{proof}
On the associated catenoid write $\tau=\zmaxb x_\beta(s_\beta)$.
Then $\rho(x_\beta(s_\beta))=z_\beta(s_\beta)$ and
$\dd\tau/\dd s_\beta=\zmaxb/z_\beta(s_\beta)$.
At $\varepsilon=2$, equations \eqref{eq:rho-dn},
\eqref{eq:key-normalization}, and \eqref{eq:lame-bloch-amplitude} give
\[
 \begin{aligned}
 \zmaxb^2 R_m(\tau,2)
 &=\zmaxb^2(1-m+m\sn^2(\tau\mid m))=1-z_\beta(s_\beta)^2,\\
 \zmaxb^2 C_m(2)&=\zmaxb^2\sqrt{(2-m)(1-m)}=\zminb.
 \end{aligned}
\]
Thus the longitude equation \eqref{eq:catenary-height} and
$\sin\beta=2\zminb\zmaxb$ identify the derivative of longitude with
the derivative of the Bloch argument:
\[
 \frac{\dd\lambda_\beta}{\dd\tau}
 =\frac{\sin\beta}{2\zmaxb(1-z_\beta(s_\beta)^2)}
 =\frac{C_m(2)}{R_m(\tau,2)}.
\]
Fix $s_0\in\R$ and put $\tau_0=\zmaxb x_\beta(s_0)$.
Since $\zmaxb x_\beta(s_0+\pi)=\tau_0+T$ and $R_m(\cdot,2)$ is
$T$-periodic, \eqref{eq:explicit-real-phase} gives
\[
 \begin{aligned}
 \Theta_2(2)
 &=\int_{\tau_0}^{\tau_0+T}\frac{C_m(2)}{R_m(\tau,2)}\dd\tau\\
 &=\int_{s_0}^{s_0+\pi}(\partial_{s_\beta}\lambda_\beta)(u)\dd u\\
 &=\lambda_\beta(s_0+\pi)-\lambda_\beta(s_0)=2\pi q_\beta,
 \end{aligned}
\]
where the last equality is \eqref{eq:q-beta-profile-increment}.
The corresponding multipliers follow
from Lemma~\ref{lem:standard-floquet-phase}.
The range \eqref{eq:otsuki-range} and the strict monotonicity in
Lemma~\ref{lem:phase-monotonicity} yield
\[
 \pi<\Theta_2(\varepsilon)\le2\pi q_\beta<\sqrt2\,\pi<2\pi,
 \qquad 1+m<\varepsilon\le2.
\]
The discriminant identity in Lemma~\ref{lem:standard-floquet-phase}
then gives $|\mathcal D_m(\varepsilon)|<2$ on this interval.
\end{proof}

\subsection{Single-mode counting}

For a fixed boundary phase $\alpha$, set
\[
 \theta_*(\alpha):=\arccos(\cos\alpha)
 =\dist(\alpha,2\pi\Z)\in[0,\pi].
\]
On $[m,1]$ and $[1+m,2]$, the Floquet criterion is $\cos\Theta_j(\varepsilon)=\cos\alpha$.
Since $\Theta_1$ takes values in $[0,\pi]$ and $\Theta_2$ takes values in
$[\pi,\Theta_2(2)]\subset[\pi,2\pi)$, the corresponding phase conditions are
\[
 \Theta_1(\varepsilon)=\theta_*(\alpha)
 \quad\text{on }[m,1],\qquad
 \Theta_2(\varepsilon)=2\pi-\theta_*(\alpha)
 \quad\text{on }[1+m,2].
\]

\begin{lemma}\label{lem:one-per-band}
Fix $\alpha$. The operator $A_m(\alpha)$ has a unique eigenvalue
$\varepsilon\in[m,1]$, which is simple, including at the band edges, and satisfies
\[
 \Theta_1(\varepsilon)=\theta_*(\alpha).
\]
In $[1+m,2]$, $A_m(\alpha)$ has
an eigenvalue if and only if
\[
 2\pi-\theta_*(\alpha)\leq \Theta_2(2).
\]
When an eigenvalue exists in this interval, it is unique and simple;
denoting it by $\varepsilon$, we have
\[
 \Theta_2(\varepsilon)=2\pi-\theta_*(\alpha).
\]
\end{lemma}

\begin{proof}
By Lemmas~\ref{lem:standard-floquet-phase} and \ref{lem:phase-monotonicity},
$\Theta_1$ maps $[m,1]$ bijectively onto $[0,\pi]$, and $\Theta_2$ maps
$[1+m,2]$ bijectively onto $[\pi,\Theta_2(2)]$. The first target phase is
always attained. The second is attained precisely when
$2\pi-\theta_*(\alpha)\leq\Theta_2(2)$, since
$2\pi-\theta_*(\alpha)\geq\pi$. Each target in the corresponding range
gives exactly one eigenvalue.

The correspondence between solutions and their initial data gives
\[
 \dim_\C\ker(A_m(\alpha)-\varepsilon)
 =\dim_\C\ker(M_m(\varepsilon)-\e^{\ii\alpha}I_2).
\]
On $(m,1)$, Lemma~\ref{lem:periodic-spectral-input}(2), with
$E_0=m$ and $E_1=1$, gives $|\mathcal D_m(\varepsilon)|<2$.
On $(1+m,2]$, the same strict inequality follows from
Proposition~\ref{prop:rotational-coordinate-multiplier}. Thus the
Floquet multipliers are distinct on both intervals, and every eigenvalue satisfying the multiplier condition is simple. At the three band edges, simplicity follows from
Proposition~\ref{prop:lame-floquet-basics}.
\end{proof}

\begin{proposition}\label{prop:single-mode-count}
Let $E=E(\eta)$ be the spectral threshold of the chosen Fourier mode. Then
\begin{equation}\label{eq:single-mode-count}
 I_\beta(\eta,\alpha)=
 \begin{cases}
  0,
  &|\eta|\ge1,\\[1mm]
  \indone_{\{2\cos\alpha>\mathcal D_m(E)\}},
  &\zmaxb\le|\eta|<1,\\[1mm]
  1,
  &\zminb<|\eta|<\zmaxb,\\[1mm]
  1+\indone_{\{2\cos\alpha<\mathcal D_m(E)\}},
  &0\le|\eta|\le \zminb.
 \end{cases}
\end{equation}
Here $\indone$ denotes the indicator function.
In particular,
\[
 I_\beta(\eta,\alpha)\in\{0,1,2\}.
\]
For $E=E(\eta)\in[m,1]\cup[1+m,2]$,
\[
 2\cos\alpha=\mathcal D_m(E)
\]
if and only if $2$ is an eigenvalue of the weighted operator
$\mathcal L_{\eta,\alpha}$.
\end{proposition}

\begin{proof}
Proposition~\ref{prop:sharp-cutoff} gives $I_\beta(\eta,\alpha)=0$ for $|\eta|\ge1$.
For $|\eta|<1$, consider the three ranges of $E=E(\eta)$ in
\eqref{eq:energy-frequency-regions}. Apply Lemma~\ref{lem:one-per-band} in each spectral band. On the first band, the unique eigenvalue
for phase $\alpha$ lies below the threshold $E$ precisely when
\[
 \theta_*(\alpha)<\Theta_1(E)
 \quad\Longleftrightarrow\quad
 2\cos\alpha>\mathcal D_m(E),
\]
where we use $\cos\theta_*(\alpha)=\cos\alpha$ and the strict decrease of
cosine on $[0,\pi]$. If the threshold lies in the gap $1<E<1+m$, the unique
first-band eigenvalue contributes. Formula~\eqref{eq:lame-spectrum}
excludes spectrum below $m$ and in $(1,1+m)$, so the count is one.

For a threshold $E\in[1+m,2]$, the first-band eigenvalue
always contributes. An additional eigenvalue lies below $E$ precisely when
\[
 2\pi-\theta_*(\alpha)<\Theta_2(E)
 \quad\Longleftrightarrow\quad
 2\cos\alpha<\mathcal D_m(E),
\]
where cosine is strictly increasing on $[\pi,2\pi]$ and
$\cos(2\pi-\theta_*(\alpha))=\cos\alpha$. Together with the spectral characterization \eqref{eq:lame-spectrum},
Lemma~\ref{lem:one-per-band} excludes any further eigenvalues below the
threshold $E\le2$.
This proves \eqref{eq:single-mode-count}, including the band-edge cases.
Finally, the discriminant equality characterizes
$\ker(A_m(\alpha)-E(\eta))\ne0$ by
\eqref{eq:floquet-discriminant-criterion}; by \eqref{eq:threshold-lame-equation} this is equivalent to
$\ker(\mathcal L_{\eta,\alpha}-2)\ne0$.
\end{proof}

\section{Global spectral counting}\label{sec:global-counting}

Throughout this section, let $Q_c^h$ be a compact quotient with
$0<c<1/2$, $h>0$, and $h\ne1$. We use the reduced data in \eqref{eq:rational-data}.

The complete mode decomposition in Proposition~\ref{prop:mode-separation}
and the frequency bound in Proposition~\ref{prop:sharp-cutoff} give
\begin{equation}\label{eq:global-formula}
 \mathcal N_{Q_c^h}(2)
 =\sum_{a=0}^{N-1}
 \sum_{\substack{k\in\Z\\|\eta_{a,k}|<1}}
 I_\beta\bigl(\eta_{a,k},\alpha_{a,k}\bigr).
\end{equation}
Here the mode parameters are given by \eqref{eq:eta-alpha} and
\eqref{eq:alpha-definition}, and each summand is given by
\eqref{eq:single-mode-count}. The sum is finite, with all contributions
in $\{0,1,2\}$.

\subsection{Grouping modes by frequency}

The mode sum \eqref{eq:global-formula} is indexed by pairs $(a,k)$,
and different pairs may yield the same Fourier frequency.
Their contributions need not coincide, since their boundary phases
may differ. We therefore group the modes by frequency.
Within each group, the spectral threshold is fixed, so the single-mode
count depends only on the boundary phase.
We show below that these phases are equally spaced on the circle;
the phase inequalities in \eqref{eq:single-mode-count} then allow
their contributions to be summed by counting points on arcs.

Continue to write
\[
 R=\sqrt{j^2+\nu^2},
 \qquad
 D=\frac r{\gcd(r,\nu)}=\frac N\nu.
\]
Since $a_h=R/\nu$, the Fourier frequency is
\[
 \eta_{a,k}=\frac{\nu k+ja}{R}.
\]
We group the modes by $n:=\nu k+ja\in\Z$. Indeed, in the original
coordinates,
\[
 \e^{\ii(n/R)y}w(x)
 =\e^{\ii nt/\nu}\,\e^{\ii(n/R)Y(s)}w(x(s)),
\]
so each group is the orbit-frequency subspace used in
Theorem~\ref{thm:interior-main}.

\begin{lemma}\label{lem:regular-polygon-layer}
Fix $n\in\Z$. Let $a_n\in\{0,\dots,\nu-1\}$ be the unique solution of
\begin{equation}\label{eq:ell-n-congruence}
 ja_n\equiv n\pmod\nu,
\end{equation}
and set
\[
 k_n:=\frac{n-ja_n}{\nu}\in\Z.
\]
Then all pairs $(a,k)$ with $0\le a<N$ satisfying $\nu k+ja=n$ are precisely
\begin{equation}\label{eq:layer-all-solutions}
 (a,k)=(a_n+\nu t,\,k_n-jt),
 \qquad t=0,\dots,D-1.
\end{equation}
Define the phase offset
\[
 \alpha_n^0
 :=2\pi a_n\frac pr-\frac{n}{R}\,d_y
 \pmod{2\pi}.
\]
The boundary phases of these modes form the set
\begin{equation}\label{eq:regular-polygon-phase-set}
 \left\{
 \alpha_n^0+\frac{2\pi \ell}{D}\pmod{2\pi}:
 \ell=0,\dots,D-1
 \right\}.
\end{equation}
Thus there are exactly $D$ modes with frequency $n/R$, indexed by
the pairs in \eqref{eq:layer-all-solutions}.
\end{lemma}

\begin{proof}
Since $\gcd(j,\nu)=1$, the congruence \eqref{eq:ell-n-congruence}
determines $a_n$ uniquely, and all integer solutions of $\nu k+ja=n$ are
\[
 (a,k)=(a_n+\nu t,k_n-jt),\qquad t\in\Z.
\]
The bounds $0\le a_n<\nu$ and $N=\nu D$ make $0\le a<N$ equivalent to
$0\le t<D$, proving \eqref{eq:layer-all-solutions}.

All these modes have frequency $n/R$. Substituting
\eqref{eq:layer-all-solutions} into \eqref{eq:alpha-definition} gives
\[
 \alpha_{a_n+\nu t,k_n-jt}
 \equiv\alpha_n^0+2\pi t\nu\frac pr\pmod{2\pi}.
\]
Since $\gcd(p,r)=1$, the reduced denominator of $\nu p/r$ is
$r/\gcd(r,\nu)=D$. Its first $D$ multiples modulo $1$ therefore form
the set $\{\ell/D:0\le\ell<D,\ \ell\in\Z\}$.
Adding the offset $\alpha_n^0$ after multiplication by $2\pi$ gives
\eqref{eq:regular-polygon-phase-set}.
\end{proof}

The strict and non-strict phase inequalities correspond to open and closed arcs, respectively.

\begin{lemma}\label{lem:polygon-arc-count}
Let $D\in\Z_{>0}$, let $\alpha\in\R$ be a phase offset, and let $0\le B\le\pi$. Define
\begin{align*}
 C_D^{<}(\alpha,B)
 &:={\#}\left\{t\in\{0,\ldots,D-1\}:
 \dist\!\left(\alpha+\frac{2\pi t}{D},2\pi\Z\right)<B\right\},\\
 C_D^{\le}(\alpha,B)
 &:={\#}\left\{t\in\{0,\ldots,D-1\}:
 \dist\!\left(\alpha+\frac{2\pi t}{D},2\pi\Z\right)\le B\right\}.
\end{align*}
Set
\begin{equation*}
 x:=\frac{D\alpha}{2\pi},\qquad b:=\frac{DB}{2\pi}\in\left[0,\frac D2\right].
\end{equation*}
Then
\begin{align*}
 C_D^{<}(\alpha,B)
 &=\max\left\{0,
 \left\lceil b-x\right\rceil
 +\left\lceil b+x\right\rceil-1\right\},\\
 C_D^{\le}(\alpha,B)
 &=\min\left\{D,
 \left\lfloor b-x\right\rfloor
 +\left\lfloor b+x\right\rfloor+1\right\}.
\end{align*}
In particular, when $\alpha\equiv0\pmod{2\pi/D}$ and $0\le B<\pi$,
\begin{equation*}
 C_D^{\le}(\alpha,B)=2\lfloor b\rfloor+1.
\end{equation*}
\end{lemma}

\begin{proof}
With the scaled coordinates $x$ and $b$, the strict and
non-strict inequalities become $\dist(x+t,D\Z)<b$ and $\dist(x+t,D\Z)\le b$,
respectively. We count their integer representatives in
\[
 (-b-x,b-x)\qquad\text{and}\qquad[-b-x,b-x],
\]
noting that the two endpoints of the closed interval may represent the
same point on the circle.
The open-interval count is
\[
 \begin{aligned}
 \#\bigl(\Z\cap(-b-x,b-x)\bigr)
 &=\max\{0,\lceil b-x\rceil-\lfloor-b-x\rfloor-1\}\\
 &=\max\{0,\lceil b-x\rceil+\lceil b+x\rceil-1\}.
 \end{aligned}
\]
The closed-interval count is
\[
 \begin{aligned}
 \#\bigl(\Z\cap[-b-x,b-x]\bigr)
 &=\lfloor b-x\rfloor-\lceil-b-x\rceil+1\\
 &=\lfloor b-x\rfloor+\lfloor b+x\rfloor+1.
 \end{aligned}
\]
Since $2b\le D$, distinct representatives give distinct vertices,
except when the two closed endpoints are integers differing by $D$.
In that case they represent the same vertex, so the closed count is
capped at $D$. Both formulas are invariant under integer shifts of $x$.
Thus, when $x\in\Z$ and $B<\pi$, the closed count is obtained by setting $x=0$.
\end{proof}

\subsection{The spectral index formula}

For each $n\in\Z$, define the
frequency $\eta_n$ and corresponding spectral threshold $\varepsilon_n$ by
\[
 \eta_n:=\frac nR,\qquad
 \varepsilon_n:=E(\eta_n)
 =2-\frac{n^2}{R^2\zmaxb^2}.
\]
For $\varepsilon_n\in[m,1]\cup[1+m,2]$, define the arc half-width
\begin{equation}\label{eq:principal-discriminant-angle}
 B_n:=\arccos\!\left(\frac{\mathcal D_m(\varepsilon_n)}{2}\right)\in[0,\pi].
\end{equation}
Using $\mathcal D_m=2\cos\Theta_j$ and the range of each phase gives
\begin{equation}\label{eq:principal-angle-phase-relation}
 B_n=
 \begin{cases}
  \Theta_1(\varepsilon_n),&\varepsilon_n\in[m,1],\\[1mm]
  2\pi-\Theta_2(\varepsilon_n),&\varepsilon_n\in[1+m,2].
 \end{cases}
\end{equation}
By Proposition~\ref{prop:single-mode-count}, the first-band condition
$2\cos\alpha>\mathcal D_m(\varepsilon_n)$ is equivalent to
$\theta_*(\alpha)<B_n$, which selects the open arc of half-width $B_n$
centered at zero. The second-band condition
$2\cos\alpha<\mathcal D_m(\varepsilon_n)$ is equivalent to $\theta_*(\alpha)>B_n$,
which selects the complement of the corresponding closed arc.

\begin{theorem}\label{thm:finite-discriminant-count}
Under the standing assumptions of this section, define, for $|n|<R$,
\begin{equation}\label{eq:G-n-definition}
 G_n:=
 \begin{cases}
 C_D^{<}(\alpha_n^0,B_n),
 &\zmaxb\le|\eta_n|<1,\\[1mm]
 D,&\zminb<|\eta_n|<\zmaxb,\\[1mm]
 2D-C_D^{\le}(\alpha_n^0,B_n),
 &0\le|\eta_n|\le\zminb.
 \end{cases}
\end{equation}
These cases correspond respectively to the first spectral band, the open
gap, and the interval $[1+m,2]$ in the upper spectral component.

Then $G_n$ is the total contribution of the modes with frequency $n/R$, and the
spectral index is
\begin{equation}\label{eq:finite-discriminant-count}
 \mathcal N_{Q_c^h}(2)
 =\sum_{\substack{n\in\Z\\|n|<R}}G_n
 =G_0+2\sum_{1\le n<R}G_n.
\end{equation}
\end{theorem}

\begin{proof}
By Lemma~\ref{lem:regular-polygon-layer}, after relabeling the modes,
the $D$ modes with frequency $n/R$ have boundary phases
\[
 \alpha_{n,t}\equiv\alpha_n^0+\frac{2\pi t}{D}\pmod{2\pi},
 \qquad 0\le t<D.
\]
We verify that \eqref{eq:G-n-definition} gives their total contribution:
\begin{equation}\label{eq:layer-contribution-sum}
 G_n=\sum_{t=0}^{D-1}I_\beta(\eta_n,\alpha_{n,t}).
\end{equation}
Apply Proposition~\ref{prop:single-mode-count} with $E=\varepsilon_n$,
using \eqref{eq:energy-frequency-regions} to identify the three cases.
The first-band and gap cases give $C_D^{<}(\alpha_n^0,B_n)$
and $D$, respectively. For $\varepsilon_n\in[1+m,2]$, the additional
contribution counts phases outside a closed arc, excluding equality
at the threshold. The same proposition gives
\[
 \sum_{t=0}^{D-1}I_\beta(\eta_n,\alpha_{n,t})
 =D+\#\{t\in\{0,\ldots,D-1\}:\dist(\alpha_{n,t},2\pi\Z)>B_n\}
 =2D-C_D^{\le}(\alpha_n^0,B_n).
\]
Thus \eqref{eq:layer-contribution-sum} holds in all three cases.

Regrouping \eqref{eq:global-formula} by frequency gives the first sum in
\eqref{eq:finite-discriminant-count}. Complex conjugation preserves the
real Laplacian and sends $(\eta,\alpha)$ to $(-\eta,-\alpha)$, so $G_{-n}=G_n$. Combining the terms for $n$ and $-n$ gives the second sum.
\end{proof}

At zero frequency, the identity
\eqref{eq:phase-otsuki-identification} gives an explicit contribution
and determines the parity of the index.

\begin{corollary}\label{cor:zero-layer-parity}
The zero-frequency contribution is
\begin{equation*}
 G_0=2\left\lceil Dq_\beta\right\rceil-1.
\end{equation*}
Consequently, $\mathcal N_{Q_c^h}(2)$ is odd.
\end{corollary}

\begin{proof}
For $n=0$, take $a_0=k_0=0$. Thus $\alpha_0^0=0$, $\eta_0=0$,
and $E(\eta_0)=2$. By \eqref{eq:principal-angle-phase-relation} and
\eqref{eq:phase-otsuki-identification},
\[
 B_0=2\pi-\Theta_2(2)
 =2\pi\bigl(1-q_\beta\bigr),
 \qquad 0<B_0<\pi.
\]
Since $D(1-q_\beta)<D/2$, Lemma~\ref{lem:polygon-arc-count} with $\alpha=0$ gives
\[
 C_D^{\le}(0,B_0)
 =2\left\lfloor D(1-q_\beta)\right\rfloor+1.
\]
Using the second-band case of \eqref{eq:G-n-definition},
\begin{align*}
 G_0
 &=2D-2\left\lfloor D(1-q_\beta)\right\rfloor-1\\
 &=2\left\lceil Dq_\beta\right\rceil-1,
\end{align*}
using $D-\lfloor D-x\rfloor=\lceil x\rceil$ for integer $D$.
The parity assertion follows from \eqref{eq:finite-discriminant-count}.
\end{proof}

\begin{rotationalremark}
Propositions~\ref{prop:mode-separation} and~\ref{prop:sharp-cutoff}
also apply to compact spherical catenoids. For $h=0$, we have $j=0$, $\nu=R=1$, and
the strict cutoff in Proposition~\ref{prop:sharp-cutoff} leaves only $n=0$.
For $q=q_\beta=p/r$ in lowest terms, $D=r$ and the zero-frequency
phases $2\pi a p/r$, $0\le a<r$, run through all multiples of $2\pi/r$
modulo $2\pi$. The preceding zero-frequency calculation therefore recovers
Penskoi's formula \cite{PenskoiOtsuki2013},
\[
 \mathcal N_{O_{p/r}}(2)=2\lceil rq_\beta\rceil-1=2p-1.
\]
\end{rotationalremark}

\subsection{Multiplicity of the eigenvalue \texorpdfstring{$2$}{2}}

We retain the data of Theorem~\ref{thm:finite-discriminant-count}.
Only frequencies with $|n|\le R$ can contribute. At such a frequency,
each mode satisfying the Floquet criterion at $\varepsilon_n$ contributes
one complex dimension by Lemma~\ref{lem:one-per-band}.
For $0\le B\le\pi$, set
\[
 C_D^{=}(\alpha,B)
 :=\#\left\{t\in\{0,\ldots,D-1\}:
 \dist\!\left(\alpha+\frac{2\pi t}{D},2\pi\Z\right)=B\right\}
 =C_D^{\le}(\alpha,B)-C_D^{<}(\alpha,B).
\]
For $|n|\le R$, define the phase count
\begin{equation}\label{eq:H-n-definition}
 H_n:=
 \begin{cases}
 C_D^{=}\!\left(\alpha_n^0,B_n\right),
 &0\le|\eta_n|\le \zminb\ \text{or}\ \zmaxb\le|\eta_n|\le1,\\[1mm]
 0,&\zminb<|\eta_n|<\zmaxb.
 \end{cases}
\end{equation}
Equivalently, on either spectral band,
\[
 H_n=\#\left\{t\in\{0,\ldots,D-1\}:
 2\cos\left(\alpha_n^0+\frac{2\pi t}{D}\right)=\mathcal D_m(\varepsilon_n)
 \right\}.
\]

\begin{corollary}\label{cor:threshold-multiplicity}
Under the hypotheses of Theorem~\ref{thm:finite-discriminant-count},
\begin{equation}\label{eq:threshold-multiplicity-count}
 \operatorname{mult}_2(Q_c^h)
 =\sum_{\substack{n\in\Z\\|n|\le R}}H_n
 =H_0+2\sum_{1\le n\le R}H_n.
\end{equation}
In particular, $\operatorname{mult}_2(Q_c^h)$ is even.
\end{corollary}

\begin{proof}
By \eqref{eq:threshold-lame-equation} and \eqref{eq:lame-quasiperiodic-bc},
the change of variables $w\mapsto\widetilde w$ induces the linear isomorphism
\[
 \ker(\mathcal L_{\eta,\alpha}-2)
 \cong\ker\bigl(A_m(\alpha)-E(\eta)\bigr).
\]
If $|n|>R$, then $|\eta_n|>1$ and $\varepsilon_n<m$. Since $A_m(\alpha)\ge m$ for
every phase, no mode at this frequency contributes an eigenfunction at $2$.
The two cutoff conventions can be read directly from
\[
 \varepsilon_n-m=\frac{1-n^2/R^2}{\zmaxb^2}.
\]
If $R$ is an integer, the endpoint layers $n=\pm R$ have $\varepsilon_n=m$
and contribute nothing to the strict count. An eigenfunction at $2$ exists there only for
$\alpha\equiv0\pmod{2\pi}$, with profile $\dn(\tau\mid m)$. Thus the multiplicity count has
frequency range $|n|\le R$.

For $\varepsilon_n\in[m,1]\cup[1+m,2]$, each nonzero eigenspace of $A_m(\alpha)$ at $\varepsilon_n$ is
one-dimensional by Lemma~\ref{lem:one-per-band}. Thus, for a fixed phase $\alpha$,
\[
 \dim_\C\ker(A_m(\alpha)-\varepsilon_n)
 =\indone_{\{\mathcal D_m(\varepsilon_n)=2\cos\alpha\}}.
\]
In the open gap the dimension is zero by \eqref{eq:lame-spectrum}.
Summing over the equally spaced phases in
Lemma~\ref{lem:regular-polygon-layer} gives exactly $H_n$.
As in the proof of
Theorem~\ref{thm:finite-discriminant-count}, conjugation gives
$H_{-n}=H_n$, proving \eqref{eq:threshold-multiplicity-count}.

At zero frequency, the admissible phases $2\pi t/D$, $0\le t<D$,
are invariant under negation modulo $2\pi$. Since
$B_0=2\pi(1-q_\beta)\in(0,\pi)$, the phases $B_0$ and $-B_0$ are
distinct modulo $2\pi$. Thus either both are admissible or neither is,
so $H_0$ is even. Together with $H_{-n}=H_n$, this proves that
$\operatorname{mult}_2(Q_c^h)$ is even.
\end{proof}

The two complex coordinates of $\overline X_c^h$ in
\eqref{eq:global-helicoidal-parametrization} have orbit factors
$\exp(\ii jt/\nu)$ and $\exp(\ii t)$, respectively. Both are
eigenfunctions at $2$, so $H_j\ge1$ and $H_\nu\ge1$. Since $h\ne1$,
$j$ and $\nu$ are distinct positive integers, and
\eqref{eq:threshold-multiplicity-count} gives
$\operatorname{mult}_2(Q_c^h)\ge4$.

Theorem~\ref{thm:interior-main} follows from
Theorem~\ref{thm:finite-discriminant-count} and
Corollaries~\ref{cor:zero-layer-parity} and~\ref{cor:threshold-multiplicity}.

\section*{Disclosure on AI assistance}
The author used AI-assisted tools,
principally ChatGPT, for brainstorming, literature searches, manuscript
editing, and computational assistance. AI-generated suggestions were
reviewed by the author and were not treated as mathematical authority.
The author is responsible for checking the mathematical arguments,
calculations, citations, and final text of the manuscript.

\end{document}